\documentclass[final,hidelinks,onefignum,onetabnum]{siamart251216}

\usepackage{amssymb}
\usepackage{booktabs}
\usepackage{CJKutf8}

\newsiamremark{remark}{Remark}
\let\citep\cite

\allowdisplaybreaks[1]
\newcommand{\Czero}{\mathcal C_{\mathrm p,x,0}}
\newcommand{\ip}[2]{m_h\!\left(#1,#2\right)}

\newcommand{\ah}{a_h}
\newcommand{\Gh}{\mathbb G_h}\newcommand{\Dt}{\delta_t}
\newcommand{\norm}[1]{\left\lVert#1\right\rVert}
\newcommand{\zn}[1]{\norm{#1}_{0,h}}
\newcommand{\an}[1]{\left|#1\right|_{1,h}}
\newcommand{\Cp}{\mathcal C_{\mathrm p,x}}
\newcommand{\emu}{e_\mu}

\graphicspath{{Fig/}{figure/}}

\headers{ CH model with dynamic boundaries and mass exchange }{D. Xu, H. Guo, and Z. Zhang}

\title{ Numerical analysis for the Cahn-Hilliard model with dynamic boundary condition and mass exchange}
\ifpdf
\hypersetup{
  pdftitle={A unified finite difference analysis of a stabilized linear Cahn-Hilliard scheme with dynamic boundary conditions and mass exchange},
  pdfauthor={Dandan Xu, Hanlin Guo, and Zhengru Zhang}
}
\fi

\author{Dandan Xu\thanks{School of Mathematical Sciences,
  Beijing Normal University, Beijing 100875, P.R. China}
  \and Hanlin Guo\footnotemark[1]
  \and Zhengru Zhang\thanks{Laboratory of Mathematics and Complex Systems,
  Ministry of Education, and School of Mathematical Sciences,
  Beijing Normal University, Beijing 100875, P.R. China.
  Corresponding author.
  Email: \href{mailto:zrzhang@bnu.edu.cn}{zrzhang@bnu.edu.cn}.}}

\begin{document}
\begin{CJK*}{UTF8}{gbsn}

\maketitle

	\begin{abstract}
In this paper, a semi-implicit linear finite difference scheme is proposed
for the two-dimensional Cahn-Hilliard model with dynamic boundary condition. Here the double-well polynomial potentials
are involved in both the bulk and boundary equations. This model shares
the universal characteristics of total free energy dissipation and total
mass conservation, but mass exchange may occur between the bulk and the
boundary. In the convergence analysis, we introduce a discrete bulk--boundary
inner product and the induced norms to fit the dynamic boundary
conditions. In the space of grid functions with zero discrete total
mass, we extend the ordinary Poincar\'e  inequality and the inverse inequality to the ones associated with the norms just defined.
In order to force the discrete error to be compatible with this
conservation law, we introduce a correction of order \(O(h^2)\) to the
exact solution of the model to ensure that the corresponding
discrete error has zero total mass, so that its negative norm is
well-defined in the following analysis. Under suitable regularity assumptions and a  loose refinement condition
about \(\Delta t\) and \(h\), we prove an optimal \(O(\Delta t+h^2)\)
error estimate in the negative norm and obtain a uniform
bound for the numerical solution. Using this bound, we further establish an optimal error estimate  in
the \(\ell^\infty(0,T_f;H^1_{h,\mathrm c})\) norm and derive a sufficient
condition on the stabilization parameters for discrete energy
dissipation. The numerical analysis approach in this paper can  provide a general framework to derive error estimates for more gradient flow problems with dynamic boundary conditions.

	\end{abstract}

	
	\section{Introduction}

\begingroup
The Cahn-Hilliard equation was originally developed to describe phase separation and demixing
processes in binary mixtures~\cite{cahn1958free}.
For analytical and computational convenience, it is often posed with
periodic or homogeneous Neumann boundary conditions. At a solid wall,
the homogeneous Neumann conditions impose zero normal mass flux,
preventing mass exchange between the bulk and the boundary. In the
isotropic setting, they also force a regular interface to meet the
wall at a fixed angle of $90^\circ$. In many practical situations,
the boundary plays an active role and cannot be neglected. Examples
include moving contact lines{~\cite{thompson1989contact}}
and short-range interactions between the
mixture and a solid wall. These considerations motivate the involvement
of a surface free energy~\cite{fischer1997novel,fischer1998time}.
The resulting total free energy is
\[
\begin{aligned}
E_{\mathrm{total}}(\phi,\psi)
&:=E_{\mathrm{bulk}}(\phi)+E_{\mathrm{surf}}(\psi)\\
&=\int_\Omega
  \left(\frac{\varepsilon}{2}|\nabla\phi|^2
  +\frac{1}{\varepsilon}F(\phi)\right)\,\mathrm d\mathbf x
  +\int_\Gamma
  \left(\frac{\delta\kappa}{2}|\nabla_\Gamma\psi|^2
  +\frac{1}{\delta}G(\psi)\right)\,\mathrm dS,
\end{aligned}
\]
where $\Omega\subset\mathbb R^d$ ($d=2,3$) is a bounded domain
with smooth boundary $\Gamma=\partial\Omega$, $\phi$ is the bulk
phase field, and $\psi=\phi|_\Gamma$ is its boundary trace.
Here $\nabla_\Gamma$ denotes the surface gradient,
$\varepsilon,\delta>0$ are the bulk and surface interfacial
parameters, respectively, and $\kappa>0$
{weights the surface gradient term.  We take the polynomial double-well potentials
$F(r)=G(r)=\tfrac14(r^2-1)^2$.}

Various dynamic boundary conditions have been proposed to couple
the evolution of the surface phase field to the bulk
dynamics~\cite{fischer1997novel,fischer1998time,goldstein2011cahn,
liu2019energetic,knopf2021phase}.
 For a comprehensive overview of
mathematical models for the Cahn-Hilliard equation with various
dynamic boundary conditions up to 2022, we refer the reader to
Wu~\cite{H2022}.
{The Goldstein-Miranville-Schimperna (GMS) model~\cite{goldstein2011cahn} couples the bulk
and boundary through the chemical-potential trace relation and
allows mass exchange between the bulk and the boundary. This work
focuses on the GMS model, governed by the following system}
\begin{equation}\label{eq:gms-general}
\left\{
\begin{aligned}
\partial_t\phi
&=\Delta\mu,
&&\text{in }\Omega\times(0,T_f),\\
\mu
&=-\varepsilon\Delta\phi+\varepsilon^{-1}F'(\phi),
&&\text{in }\Omega\times(0,T_f),\\
\psi&=\phi|_\Gamma,\qquad \mu_\Gamma=\mu|_\Gamma,
&&\text{on }\Gamma\times(0,T_f),\\
\partial_t\psi
&=\Delta_\Gamma\mu_\Gamma-\partial_{\mathbf n}\mu,
&&\text{on }\Gamma\times(0,T_f),\\
\mu_\Gamma
&=-\delta\kappa\Delta_\Gamma\psi
  +\delta^{-1}G'(\psi)+\varepsilon\partial_{\mathbf n}\phi,
&&\text{on }\Gamma\times(0,T_f).
\end{aligned}
\right.
\end{equation}
Here $\mu$ and $\mu_\Gamma$ denote the bulk and surface chemical
potentials, $\Delta_\Gamma$ is the Laplace--Beltrami operator, and
$\partial_{\mathbf n}$ denotes the outward normal derivative.
The initial data are $\phi(\cdot,0)=\phi_0$ and
$\psi(\cdot,0)=\phi_0|_\Gamma$.

For sufficiently smooth solutions, the GMS model satisfies the
following laws for total mass conservation and free energy dissipation:
\[
\begin{aligned}
\frac{\mathrm d}{\mathrm dt}
\left(\int_\Omega\phi\,\mathrm d\mathbf x
+\int_\Gamma\psi\,\mathrm dS\right)=0,~
\frac{\mathrm d}{\mathrm dt}E_{\mathrm{total}}(\phi,\psi)
=-\int_\Omega|\nabla\mu|^2\,\mathrm d\mathbf x
  -\int_\Gamma|\nabla_\Gamma\mu_\Gamma|^2\,\mathrm dS
  \le 0.
\end{aligned}
\]

Numerical methods for Cahn-Hilliard equations with dynamic boundary
conditions have attracted increasing attention in recent years~\cite{cherfils2010numerical,israel2015numerical,
metzger2021efficient,knopf2021phase,metzger2023convergent,liu2024efficient,meng2023second,meng2025second,CalatroniColli2013,ColliFukaoLam2019,guo2026uniquely,LeeLee2026}. For the GMS model, Harder and Kov\'acs~\cite{harder2022error}
	proved optimal-order error estimates for a bulk--surface
	finite element semidiscretization. Bullerjahn and
	Kov\'acs~\cite{bullerjahn2025error} subsequently obtained
	optimal-order fully discrete error estimates using linearly
	implicit backward differentiation formulae (BDF) of orders
	one to five. Bullerjahn~\cite{bullerjahn2026almost} further
	exploited almost mass conservation of the error and a
	bulk--surface Poincar\'e--Wirtinger inequality to extend
	the analysis to a broader family of dynamic boundary models
	and to evolving surfaces. These studies  provided the convergence analysis, but the discrete free energy was not discussed therein. 
 Okumura and
Fukao~\cite{okumura2024structure} developed nonlinear
	structure-preserving schemes for the two-dimensional GMS
	and Liu--Wu models, established discrete mass conservation and
	energy-dissipation laws, and investigated solvability for
	the GMS scheme. Bao and Zhang analyzed first-order stabilized linear time
discretizations for the Liu--Wu and the Knopf-Lam-Liu-Metzger (KLLM)
models with reaction-rate-dependent dynamic boundary
conditions,
respectively~\cite{Bao2021CMS,bao2021numerical}.
The error analyses in~\cite{Bao2021CMS,bao2021numerical} concern time-semidiscrete schemes and assume that the second derivatives of the bulk and surface potentials are globally bounded and Lipschitz continuous.
	Since the Cahn-Hilliard equations with dynamic boundary conditions
	are essentially  \(H^{-1}\) gradient flow problems, an \(H^{-1}\)-type
	error estimate seems  reasonable and necessary. In fact, the discrete \(H^{-1}\) norm
	is well-defined for functions in the zero-total-mass space. For the
	fully discrete scheme for the Cahn-Hilliard model with dynamic
	boundary conditions, the discrete error does not necessarily satisfy
	the zero-total-mass condition, and it is therefore necessary to
	develop a correction to the grid values of the exact solution.
For the Liu-Wu model, in which the bulk and boundary masses are
conserved separately, Guo et al.~\cite{guo2025convergence} combined
Fourier projection with a trigonometric correction that leaves the
boundary traces unchanged to derive fully discrete error estimates
for a positivity-preserving finite difference scheme with a
Flory--Huggins potential~\cite{guo2026uniquely}. Our earlier work~\cite{xu2026stable} used the
same mass correction together with a higher-order temporal expansion
to obtain fully discrete error estimates for a stabilized linear
scheme. In~\cite{guo2025convergence,xu2026stable} the correction function to the exact solution is designed only for the bulk part because the bulk and boundary masses are conserved separately.

 In this paper, we propose a stabilized semi-implicit linear finite
 difference scheme for solving the GMS model with dynamic boundary
 conditions. In this model, mass exchange occurs between the bulk and
 the boundary, which is different from the previously studied Liu-Wu model~\cite{xu2026stable} whose bulk and boundary masses are conserved
 separately. In the convergence analysis, the following
 non-standard techniques are presented to fit the essential characteristic  associated with the dynamic boundary
 conditions: (1) A discrete bulk--boundary inner product and its
 induced norms are introduced.  It is noted that the discrete bulk--boundary
 \(H^{-1}_{h,\mathrm c}\) norm plays an important role in the convergence
 analysis; (2)  The discrete bulk--boundary Poincar\'e inequality, an
 inverse estimate, and other inequalities associated with the newly
 defined norms are established; (3) A time-dependent correction of order $O(h^2)$ is applied to the grid values of the exact solution in the bulk and on the boundary so that the discrete error lies in the zero-total-mass space and its $H^{-1}_{h,\mathrm c}$ norm is well defined. Under suitable regularity assumptions and with the help of the above
 non-standard techniques, the error in  negative norm is analyzed
 with optimal order \(O(\Delta t+h^2)\)  and a uniform bound for the
 numerical solution is also obtained. Based on this error estimate in the
 negative norm, we further establish an error estimate in the discrete bulk-boundary \(H^1_{h,\mathrm c}\) norm. The boundedness of the numerical solution  is used to derive sufficient conditions on the stabilization parameters for discrete energy dissipation. The convergence analysis method proposed in this paper can
 serve as a general framework to derive error estimates for the finite difference schemes of more gradient flow problems with dynamic boundary conditions.  Finally, some numerical experiments are carried out to verify the theoretical properties such as energy dissipation and the convergence order. Total mass conservation and mass exchange between the bulk and the boundary are also observed.

	The rest of the paper is organized as follows.
	Section~\ref{sec:scheme} introduces the discrete notation
	and the stabilized semi-implicit linear finite
	difference scheme, and gives its unique
	solvability and total mass conservation.
	Section~\ref{sec:error} develops the discrete bulk-boundary
	framework, constructs the mass-corrected  function,
	and establishes the fully discrete error estimates and a
	maximum-norm bound.
	Section~\ref{secEner} derives sufficient stabilization
	conditions for discrete energy dissipation.
	Section~\ref{sec:numerical-experiments} presents some numerical
	experiments, and Section~\ref{sec:conclusion} concludes
	the paper.
	\par
\endgroup

\section{The stabilized, semi-implicit linear fully discrete finite
difference scheme}\label{sec:scheme}

In this section, we develop a fully discrete, stabilized semi-implicit
linear finite difference scheme for the GMS model~\eqref{eq:gms-general}.
First, we introduce the notation for the two-dimensional spatial
discretization. An extension to the three-dimensional case is
straightforward.

For simplicity, we take the computational domain to be the unit square
$\Omega=(0,1)^2$, with periodicity in $x$ and physical
boundary conditions on the bottom and top boundaries
$\Gamma_B=[0,1]\times\{0\}$ and $\Gamma_T=[0,1]\times\{1\}$.
The uniform mesh has spacing $\Delta x=\Delta y=h=1/N$, where
$N\in\mathbb N$, and grid points $(x_i,y_j)=(ih,jh)$ for
$0\le i<N$ and $0\le j\le N$. The grid space is
\[
\mathcal C_{\mathrm p,x}
:=
\bigl\{(f_{i,j}) \mid f_{i+N,j}=f_{i,j},\
i\in\mathbb Z,\ 0\le j\le N\bigr\}.
\]
The extended space $\mathcal C_{\mathrm p,x}^{+}$ includes the ghost
rows $j=-1$ and $j=N+1$, with the same periodicity in $x$.

The bulk nodal inner product and norm are
\[
\langle f,g\rangle
:=h^2\sum_{i=0}^{N-1}\sum_{j=0}^{N}w_j f_{i,j}g_{i,j},
\qquad \|f\|_2^2:=\langle f,f\rangle,
\]
where \(w_0=w_N=1/2\) and \(w_j=1\) for \(1\le j<N\).
For extended grid functions, these sums are taken over the physical
grid only.

The forward differences are
\[
(D_xf)_{i+1/2,j}:=\frac{f_{i+1,j}-f_{i,j}}{h},
\qquad
(D_yf)_{i,j+1/2}:=\frac{f_{i,j+1}-f_{i,j}}{h},
\]
and the discrete gradient is \(\nabla_h f:=(D_xf,D_yf)^T\).
For \(f\in\mathcal C_{\mathrm p,x}^{+}\), the five-point Laplacian
at the physical nodes is
\[
(\Delta_hf)_{i,j}
:=\frac{f_{i+1,j}+f_{i-1,j}+f_{i,j+1}+f_{i,j-1}-4f_{i,j}}{h^2},
\qquad 0\le j\le N.
\]
For vector grid functions \(\mathbf f=(f^x,f^y)^T\) and
\(\mathbf g=(g^x,g^y)^T\) defined on the physical edges, set
\[
\begin{aligned}
\lbrack f^x,g^x\rbrack_{\mathrm x}
:=h^2\sum_{i=0}^{N-1}\sum_{j=0}^{N}
      w_j f^x_{i+1/2,j}g^x_{i+1/2,j},\quad
\lbrack f^y,g^y\rbrack_{\mathrm y}
:=h^2\sum_{i,j=0}^{N-1}f^y_{i,j+1/2}g^y_{i,j+1/2}.
\end{aligned}
\]
The edge inner product is
\([\mathbf f,\mathbf g]:=[f^x,g^x]_{\mathrm x}
+[f^y,g^y]_{\mathrm y}\), with
\(\|\mathbf f\|_2^2:=[\mathbf f,\mathbf f]\).

The two boundaries share the one-dimensional periodic grid space
\[
\mathcal C_{\mathrm p,x}(\Gamma_B)
=\mathcal C_{\mathrm p,x}(\Gamma_T)
=\mathcal C_{\mathrm p,x}(\Gamma)
:=\bigl\{(f_i)\mid f_{i+N}=f_i,\ i\in\mathbb Z\bigr\}.
\]
The boundary nodal inner product and norm are
\[
\langle f,g\rangle_\Gamma:=h\sum_{i=0}^{N-1}f_i g_i,
\qquad \|f\|_{2,\Gamma}^2:=\langle f,f\rangle_\Gamma.
\]
On either boundary, \(D_x\) is the forward difference in \(x\),
and the tangential Laplacian is
\[
(\Delta_h^x f)_i:=\frac{f_{i+1}-2f_i+f_{i-1}}{h^2}.
\]
The corresponding boundary edge inner product and norm are
\[
[D_xp,D_xq]_\Gamma
:=h\sum_{i=0}^{N-1}(D_xp)_{i+1/2}(D_xq)_{i+1/2},
\qquad \|D_xp\|_{2,\Gamma}^2:=[D_xp,D_xp]_\Gamma.
\]
For \(f\in\mathcal C_{\mathrm p,x}^{+}\), the centered vertical
difference at the boundary nodes is
\[
(\widetilde D_y f)_{\cdot,j}
:=\frac{f_{\cdot,j+1}-f_{\cdot,j-1}}{2h},
\qquad j\in\{0,N\}.
\]

\begin{lemma}\label{lemma2.1}
For \(\psi,\phi\in\mathcal C_{\mathrm p,x}^{+}\), discrete summation
by parts gives~\citep{guo2016h2,wise2009energy}
\begin{equation}\label{1949}
\begin{aligned}
\langle\psi,\Delta_h\phi\rangle
=-[\nabla_h\psi,\nabla_h\phi]
  +\langle(\widetilde D_y\phi)_{\cdot,N},\psi_{\cdot,N}\rangle_\Gamma-\langle(\widetilde D_y\phi)_{\cdot,0},\psi_{\cdot,0}\rangle_\Gamma.
\end{aligned}
\end{equation}
For \(p^\ell,q^\ell\in\mathcal C_{\mathrm p,x}(\Gamma)\), periodic
summation by parts gives
\begin{equation}
\langle p^\ell,\Delta_h^xq^\ell\rangle_\Gamma
=-[D_xp^\ell,D_xq^\ell]_\Gamma,\qquad \ell\in\{B,T\}.
\end{equation}
\end{lemma}

	Let $T_f>0$ be the final time and $N_t$ a positive integer.
	Set $\Delta t=T_f/N_t$ and $t_n=n\Delta t$, and define
	$\delta_t v^{n+1}:=(v^{n+1}-v^n)/\Delta t$.
	For each $n=0,\ldots,N_t-1$, given $\phi^n$ on the physical grid,
	we seek $\phi^{n+1},\mu^{n+1}\in\mathcal C_{\mathrm p,x}^{+}$
	satisfying the following stabilized, semi-implicit linear
fully discrete finite difference scheme:
	\begin{align}
		\delta_t\phi^{n+1}
		&=\Delta_h\mu^{n+1},
		\label{eq.3.1}\\
		\mu^{n+1}
		&=\varepsilon^{-1}F^{\prime}(\phi^n)
		-\varepsilon\Delta_h\phi^{n+1}
		+s_1(\phi^{n+1}-\phi^n),\label{eq.3.2}\\
		\phi^{B,n+1}
		&=\phi_{\cdot,0}^{n+1},
		\quad
		\phi^{T,n+1}=\phi_{\cdot,N}^{n+1},\quad
		\mu^{B,n+1}
		=\mu_{\cdot,0}^{n+1},
		\quad
		\mu^{T,n+1}=\mu_{\cdot,N}^{n+1},
		\label{eq.3.11}	\\
		\delta_t\phi^{B,n+1}
		&=\Delta_h^x\mu^{B,n+1}
		+(\widetilde D_y\mu^{n+1})_{\cdot,0},
		\label{eq.3.3}\\
		\mu^{B,n+1}
		&=\delta^{-1}G^{\prime}(\phi^{B,n})
		-\delta\kappa\Delta_h^x\phi^{B,n+1}
		-\varepsilon(\widetilde D_y\phi^{n+1})_{\cdot,0}
		+s_2(\phi^{B,n+1}-\phi^{B,n}),\label{eq.3.4}\\
		\delta_t\phi^{T,n+1}
		&=\Delta_h^x\mu^{T,n+1}
		-(\widetilde D_y\mu^{n+1})_{\cdot,N},\label{eq.3.5}\\
		\mu^{T,n+1}
		&=\delta^{-1}G^{\prime}(\phi^{T,n})
		-\delta\kappa\Delta_h^x\phi^{T,n+1}
		+\varepsilon(\widetilde D_y\phi^{n+1})_{\cdot,N}
		+s_2(\phi^{T,n+1}-\phi^{T,n}).
		\label{eq.3.6}
	\end{align}
	To maintain second-order spatial accuracy at the boundaries, ghost points are introduced in \eqref{eq.3.3}--\eqref{eq.3.6}. From a theoretical perspective, this technique relies on the assumption that the governing
	equations \eqref{eq:gms-general} can be smoothly extended beyond the physical domain and that the exact solution
	possesses sufficient regularity, thereby ensuring that the evaluations at the ghost nodes are well-defined.

	\begin{remark}	
		In the above scheme, in order to keep the energy dissipation in the discrete sense 
		the stabilization terms $s_1(\phi^{n+1}-\phi^n)$ and $s_2(\phi^{\ell,n+1}-\phi^{\ell,n})$,
		$\ell\in\{B,T\}$ are introduced into the bulk and
		boundary equations, respectively. The energy stability analysis is presented in Section~\ref{secEner}, and the
		parameters $s_1, s_2 >0$ are determined accordingly.
	\end{remark}	
    
For the completeness of numerical analysis, in the following
proposition we give the unique solvability and discrete total mass
conservation without proof. A detailed proof can be found
in~\cite{xu2026stable}.
    \begin{proposition}[Unique solvability and total mass conservation]\label{proposition2.1}
		For any $\Delta t>0$, $s_1,s_2>0$, and prescribed
		$\phi^n\in\mathcal C_{\mathrm p,x}$,
		the proposed scheme
		\eqref{eq.3.1}--\eqref{eq.3.6} admits a unique solution
		$(\phi^{n+1},\mu^{n+1})
		\in\mathcal C_{\mathrm p,x}^{+}\times\mathcal C_{\mathrm p,x}^{+}$.
		Moreover, the scheme conserves the total discrete mass exactly:
		\begin{equation}\label{gme-3.8}
			\langle\phi^{n+1}-\phi^n,\mathbf 1\rangle
			+\sum_{\ell\in\{B,T\}}
			\langle\phi^{\ell,n+1}-\phi^{\ell,n},\mathbf 1\rangle_\Gamma
			=0,
			\qquad 0\le n<N_t.
		\end{equation}
	\end{proposition}

\section{Convergence Analysis}\label{sec:error}
In this section, we present the convergence analysis with optimal
order in $H^{-1}_{h,\mathrm c}$ and $H^{1}_{h,\mathrm c}$ norms.
The non-standard strategies including the introduced bulk--boundary
inner product, the discrete bulk-boundary Poincar\'e inequality and the
total mass correction to the exact solution highlight the advantage
of the proof framework.

\subsection{Discrete bulk-boundary norms and inequalities}
\label{subsec:discrete-foundations}
For $v\in\Cp$, let $v^B=v_{\cdot,0}$ and $v^T=v_{\cdot,N}$ denote
its bottom and top boundary traces, respectively.  In order to account for the effects of the dynamic boundary conditions,
we introduce a discrete bulk-boundary inner product and the induced
norms. Define the inner product by
\[
\begin{aligned}
m_h(u,v)
:=\langle u,v\rangle
  +\sum_{\ell\in\{B,T\}}\langle u^\ell,v^\ell\rangle_\Gamma
=h\sum_{j=0}^{N}\alpha_j\sum_{i=0}^{N-1}u_{i,j}v_{i,j},
\qquad u,v\in\Cp,
\end{aligned}
\]
where the row weights are
\[
\alpha_j:=
\begin{cases}
1+h/2, & j=0,N,\\
h,     & 1\le j\le N-1.
\end{cases}
\]
The discrete total mass and the associated zero-total-mass space are
\[
M_h(v):=m_h(v,{\mathbf 1}),
\qquad
\Czero:=\{v\in\Cp:M_h(v)=0\}.
\]
Here {$\mathbf 1$ is the constant grid function
with value one.} In particular, $M_h({\mathbf 1})=\sum_{j=0}^{N}\alpha_j=3$.

The discrete bulk-boundary bilinear form $a_h$ is defined by
\[
a_h(u,v)
:=[\nabla_hu,\nabla_hv]
+\sum_{\ell\in\{B,T\}}[D_xu^\ell,D_xv^\ell]_\Gamma,
\qquad u,v\in\Cp.
\]
The bulk-boundary $\ell^2$ norm and the $H^1_{h,\mathrm c}$
seminorm and norm are given by
\begin{align*}
\|v\|_{0,h}^2
&:=m_h(v,v)
=\|v\|_2^2+\sum_{\ell\in\{B,T\}}\|v^\ell\|_{2,\Gamma}^2,\\
|v|_{1,h}^2
&:=a_h(v,v),
\qquad
\|v\|_{1,h}^2:=\|v\|_{0,h}^2+|v|_{1,h}^2.
\end{align*}
The discrete maximum norm is
\[
\|v\|_\infty
:=\max_{\substack{0\le i<N\\0\le j\le N}}|v_{i,j}|.
\]
The discrete bulk and boundary $H_h^1$ norms are
\begin{align*}
\|v\|_{H_h^1(\Omega)}^2
&:=\|v\|_2^2+[\nabla_hv,\nabla_hv],
\qquad v\in\Cp,\\
\|w\|_{H_h^1(\Gamma)}^2
&:=\|w\|_{2,\Gamma}^2+[D_xw,D_xw]_\Gamma,
\qquad w\in\Cp(\Gamma).
\end{align*}
Consequently,
\begin{equation}\label{eq:exp-full-h1-components}
\|v\|_{1,h}^2
=\|v\|_{H_h^1(\Omega)}^2
+\sum_{\ell\in\{B,T\}}\|v^\ell\|_{H_h^1(\Gamma)}^2.
\end{equation}

	\begin{lemma}[Discrete bulk-boundary Poincar\'e inequality]
		\label{lem:poincare}
		For every $v\in\Cp$, let $\bar v_h=M_h(v)/3$. Then
		\begin{equation}\label{eq:poincare}
			\|v-\bar v_h\mathbf 1\|_{0,h}
			\le C_P|v|_{1,h},
		\end{equation}
		where $C_P=\sqrt{3/2}$ is independent of $h$.
		In particular,
		\[
		\|v\|_{0,h}\le C_P|v|_{1,h},
		\qquad \forall v\in\Czero.
		\]
	\end{lemma}

	\begin{proof}

Fix $v\in\Cp$ and define the row means by
$
b_j:=h\sum_{i=0}^{N-1}v_{i,j},~ 0\le j\le N.$
The nodal representation of $m_h$ yields
$
\bar v_h=\frac{M_h(v)}{3}
=\frac13\sum_{j=0}^{N}\alpha_j b_j.
$
Since $h\sum_{i=0}^{N-1}(v_{i,j}-b_j)=0$ for each $j$,
the squared norm can be decomposed as
\begin{align}
\|v-\bar v_h\mathbf{1}\|_{0,h}^2
=&\sum_{j=0}^{N}\alpha_j h
  \sum_{i=0}^{N-1}|v_{i,j}-b_j|^2
  +\sum_{j=0}^{N}\alpha_j|b_j-\bar v_h|^2.\label{eq-101}
\end{align}
		For a fixed $j$, it is easy to get
		\begin{align*}
			|v_{k,j}-v_{i,j}|^2
			&=
			\left|h\sum_{r=i}^{k-1}
			(D_xv)_{r+1/2,j}\right|^2\le
			(k-i)h\left(
			h\sum_{r=i}^{k-1}|(D_xv)_{r+1/2,j}|^2
			\right)\\
			&\le
			h\sum_{r=0}^{N-1}|(D_xv)_{r+1/2,j}|^2,\quad 0\le i<k<N,
		\end{align*}
		where the fact  $(k-i)h\le1$ is used.
		By symmetry, the same bound holds for all $0\le i,k<N$.
	For the first term on the right-hand side
	{of~\eqref{eq-101}, the rowwise variance identity gives}
	\begin{align*}
		\sum_{j=0}^{N}\alpha_j h\sum_{i=0}^{N-1}|v_{i,j}-b_j|^2
		&=\frac{h^2}{2}\sum_{j=0}^{N}\alpha_j
		\sum_{i,k=0}^{N-1}|v_{i,j}-v_{k,j}|^2\\
		&\le \frac h2\sum_{j=0}^{N}\alpha_j
		\sum_{i=0}^{N-1}|(D_xv)_{i+1/2,j}|^2
		=\frac12 E_x,
	\end{align*}
		where the definition of $\alpha_j$ and the trace relations give
		\begin{align*}
			E_x
			:=
			h\sum_{j=0}^{N}\alpha_j
			\sum_{i=0}^{N-1}|(D_xv)_{i+1/2,j}|^2
			=
			[D_xv,D_xv]_{\mathrm x}
			+\sum_{\ell\in\{B,T\}}
			[D_xv^\ell,D_xv^\ell]_\Gamma.
		\end{align*}

	{Vertical telescoping and the Cauchy--Schwarz inequality, using the
	row weights $h\sum_{i=0}^{N-1}1=1$, give}
		\begin{align*}
			|b_j-b_k|^2
			=
			\left|h\sum_{i=0}^{N-1}
			(v_{i,j}-v_{i,k})\right|^2
			\le
			h^2\sum_{i=0}^{N-1}\sum_{r=0}^{N-1}
			|(D_yv)_{i,r+1/2}|^2
			=:E_y,
		\end{align*}
		where $E_y=[D_yv,D_yv]_{\mathrm y}$.
		The second term on the right-hand side
		{of~\eqref{eq-101}} is estimated similarly as follows:
		\begin{align*}
			\sum_{j=0}^{N}\alpha_j|b_j-\bar v_h|^2
			=
			\frac16\sum_{j,k=0}^{N}
			\alpha_j\alpha_k|b_j-b_k|^2\le
			\frac16
			\left(\sum_{j=0}^{N}\alpha_j\right)^2E_y
			=\frac32E_y.
		\end{align*}
		Combining the two estimates and using
		$E_x+E_y=|v|_{1,h}^2$, we conclude that
		\[
		\|v-\bar v_h\mathbf 1\|_{0,h}^2
		\le\frac12E_x+\frac32E_y
		\le\frac32|v|_{1,h}^2.
		\]
		The preceding estimates yield \eqref{eq:poincare}.
		Since \(\bar v_h=0\) for \(v\in\Czero\), the second assertion follows.
	\end{proof}

	\begin{lemma}[The discrete bulk-boundary inverse operator and
		$H^{-1}_{h,\mathrm c}$ norm]\label{thm:coupled-negative-norm}
		For every $r\in\Czero$, there exists a unique
		$\Gh r\in\Czero$ satisfying
		\begin{equation}\label{eq:inverse}
			a_h(w,\Gh r)=m_h(w,r),
			\qquad \forall w\in\Cp.
		\end{equation}
		The discrete bulk-boundary inverse operator $\Gh:\Czero\to\Czero$ is linear, and
		\begin{equation}\label{eq:negative-norm}
			\|r\|_{-1,h,\mathrm c}^2
			:=m_h(r,\Gh r)
			=|\Gh r|_{1,h}^2
		\end{equation}
		defines a norm on $\Czero$, called the discrete
		bulk-boundary $H^{-1}_{h,\mathrm c}$ norm.
		The following inequalities about this negative norm  hold naturally: 
		\begin{equation}\label{eq:negative-basic-bounds}
			\begin{aligned}
				\|\Gh r\|_{0,h}
				&\le C_P\|r\|_{-1,h,\mathrm c},\\
				\|r\|_{0,h}^2
				&\le\|r\|_{-1,h,\mathrm c}|r|_{1,h},\\
				\|r\|_{-1,h,\mathrm c}
				&\le C_P\|r\|_{0,h},
			\end{aligned}
			\qquad \forall r\in\Czero,
		\end{equation}
		where $C_P$ is the constant in Lemma~\ref{lem:poincare}.
	\end{lemma}

	\begin{proof}
    The bilinear form $a_h$ is symmetric by definition.
By Lemma~\ref{lem:poincare},
$a_h(v,v)\ge C_P^{-2}\|v\|_{0,h}^2$ for all
$v\in\mathcal C_{\mathrm p,x,0}$. Hence $a_h(v,v)=0$ if and only
if $v=0$, so $a_h$ is positive definite on $\mathcal C_{\mathrm p,x,0}$.
		Consider the system \eqref{eq:inverse} in the space $\Czero$: for a fixed $r\in\Czero$, seek $\Gh r\in\Czero$ satisfying
		\[
		a_h(w,\Gh r)=m_h(w,r),
		\qquad \forall w\in\Czero.
		\]
		Since the space $\Czero$ is finite dimensional,  this problem is equivalent to solving a  linear system with a symmetric positive definite coefficient matrix. Hence, it has a unique
		solution $\Gh r\in\Czero$.

		For any $w\in\Cp$, set
	$
		w^\circ:=w-\bar w_h\mathbf 1\in\Czero.
		$
		Since $a_h(\mathbf 1,\Gh r)=0$ and
		$m_h(\mathbf 1,r)=0$, we obtain
		\[
		a_h(w,\Gh r)
		=a_h(w^\circ,\Gh r)
		=m_h(w^\circ,r)
		=m_h(w,r).
		\]
		Therefore, $\Gh r$ satisfies~\eqref{eq:inverse}
		for every $w\in\Cp$. 
		The linearity of the equation and uniqueness of the
		solution imply that $\Gh:\Czero\to\Czero$ is linear.

		Taking $w=\Gh r$ in \eqref{eq:inverse} and using
		the symmetry of $m_h$ gives
		\[
		m_h(r,\Gh r)
		=a_h(\Gh r,\Gh r)
		=|\Gh r|_{1,h}^2\ge0.
		\]
		If this quantity vanishes, Lemma~\ref{lem:poincare}
		implies $\Gh r=0$.
		Taking $w=r$ then yields
		\[
		\|r\|_{0,h}^2
		=m_h(r,r)
		=a_h(r,\Gh r)
		=0,
		\]
		so $r=0$. {Linearity of $\Gh$ and the triangle inequality for $|\cdot|_{1,h}$ give homogeneity and the triangle inequality in~\eqref{eq:negative-norm}. The bounds in~\eqref{eq:negative-basic-bounds} follow from Lemma~\ref{lem:poincare}, \eqref{eq:inverse}, and the Cauchy--Schwarz inequality.}
	\end{proof}
	The following estimate will convert the preliminary gradient bound
	into a maximum-norm bound for the numerical solution.

\begin{lemma}[Inverse inequality]\label{lem:inverse-inequality}
For every fixed $\alpha>0$, there exists a constant $C_\alpha>0$,
independent of $h$ and $v$, such that
\begin{equation}\label{eq:inverse-inequality}
    \|v\|_\infty\le C_\alpha h^{-\alpha}|v|_{1,h},
    \qquad v\in\Czero,\quad 0<h\le1.
\end{equation}
\end{lemma}

\begin{proof}
Let $I_hv$ be the continuous piecewise bilinear interpolant on the
physical grid, with periodic identification in $x$. Its nonnegative
nodal basis functions form a partition of unity. Nodal interpolation
and cellwise integration of Jensen's inequality give
\[
\|I_hv\|_{L^\infty(\Omega)}=\|v\|_\infty,
\qquad
\|I_hv\|_{L^2(\Omega)}\le\|v\|_2.
\]
For the second estimate, the integrated nodal weights are $h^2$ at
interior nodes and $h^2/2$ at the lower and upper boundary nodes.

On a cell $K_{i,j}$, direct integration gives
\begin{align*}
\int_{K_{i,j}}|\partial_x I_hv|^2
&=\frac{h^2}{3}(d_0^2+d_0d_1+d_1^2)
\le\frac{h^2}{2}(d_0^2+d_1^2),\\
\int_{K_{i,j}}|\partial_y I_hv|^2
&=\frac{h^2}{3}(e_0^2+e_0e_1+e_1^2)
\le\frac{h^2}{2}(e_0^2+e_1^2),
\end{align*}
where $d_0:=\frac{v_{i+1,j}-v_{i,j}}{h},
~d_1:=\frac{v_{i+1,j+1}-v_{i,j+1}}{h},~e_0:=\frac{v_{i,j+1}-v_{i,j}}{h},
~e_1:=\frac{v_{i+1,j+1}-v_{i+1,j}}{h}.$ Summation over all cells counts each shared
edge twice and each horizontal boundary edge once, yielding
\[
\|\nabla I_hv\|_{L^2(\Omega)}^2\le[\nabla_hv,\nabla_hv].
\]
Since $v\in\Czero$, Lemma~\ref{lem:poincare} then gives
\[
\|I_hv\|_{H^1(\Omega)}
\le\sqrt{1+C_P^2}\,|v|_{1,h}.
\]

For fixed $2\le p<\infty$, the local inverse inequality for bilinear
polynomials~\cite{ErnGuermond2021} gives
\[
\|I_hv\|_{L^\infty(K_{i,j})}
\le C_p h^{-2/p}\|I_hv\|_{L^p(K_{i,j})}{,}
\]
where $C_p$ is independent of $h$, $K_{i,j}$, and $v$.
Taking the maximum over all cells and applying the two-dimensional
Sobolev embedding $H^1(\Omega)\hookrightarrow L^p(\Omega)$ yields
\[
\|v\|_\infty
\le C_p h^{-2/p}\|I_hv\|_{L^p(\Omega)}
\le {C'_p} h^{-2/p}|v|_{1,h},
\]
{where $C'_p$ depends only on $p$ and $\Omega$.}
For the prescribed $\alpha>0$, take $p=\max\{2,2/\alpha\}$.
Then $2/p\le\alpha$, so $h^{-2/p}\le h^{-\alpha}$ for $0<h\le1$.
This proves~\eqref{eq:inverse-inequality}.
\end{proof}
\subsection{Consistency after total mass correction}
\label{subsec:consistency}

{Let $\Phi$ and $\mu_e$ denote the phase field and
chemical potential, respectively, of a classical solution of the
GMS system~\eqref{eq:gms-general} on $[0,T_f]$. For
$\ell\in\{B,T\}$, write $\Phi^\ell=\Phi|_{\Gamma_\ell}$ and
$\mu_e^\ell=\mu_e|_{\Gamma_\ell}$.} Assume that
\begin{equation}\label{eq:regularity}
\Phi\in
C^2([0,T_f];C_{\mathrm{per}}^0(\overline{\Omega}))
\cap C^1([0,T_f];C_{\mathrm{per}}^4(\overline{\Omega}))
\cap C([0,T_f];C_{\mathrm{per}}^6(\overline{\Omega})),
\end{equation}
where $C_{\mathrm{per}}^k(\overline{\Omega})$ denotes the space of
$C^k$ functions on $\overline{\Omega}$ that are periodic in $x$.
By~\eqref{eq:regularity}, $\Phi$ is continuous and hence bounded on
$\overline{\Omega}\times[0,T_f]$. Set
\begin{equation}\label{eq:M-star}
M^*:=1+\max_{(x,y,t)\in\overline{\Omega}\times[0,T_f]}
|\Phi(x,y,t)|.
\end{equation}
{On the physical grid, let
$\Phi_{i,j}^n:=\Phi(x_i,y_j,t_n)$ and
$(\mu_e^n)_{i,j}:=\mu_e(x_i,y_j,t_n)$, with boundary traces
$\Phi^{\ell,n}$ and $\mu_e^{\ell,n}$, respectively.}
Then $\|\Phi^n\|_\infty\le M^*-1$ for $0\le n\le N_t$,
where $M^*$ is independent of $h$ and $\Delta t$.
Assume exact initialization $\phi^0=\Phi^0$ on the physical grid.
By Proposition~\ref{proposition2.1},
$M_h(\phi^n)=M_h(\Phi^0)$ for $0\le n\le N_t$.
In general, the total discrete mass of $\Phi-\phi$ is not zero
(i.e., $M_h(\Phi-\phi)\neq 0$), so that the negative norm cannot be
applied directly to it. Thus, a small perturbation to the exact
solution is necessary. Let
\begin{equation}\label{eq:correction-discrete-values}
\begin{aligned}
c_h(t)&:=\frac{M_h(\Phi(t))-M_h(\Phi^0)}{3},
&\overline{\Phi}(t)&:=\Phi(t)-c_h(t)\mathbf{1},\\
c_h^n&:=c_h(t_n),
&\overline{\Phi}^n&:=\overline{\Phi}(t_n)
                  =\Phi^n-c_h^n\mathbf{1}.
\end{aligned}
\end{equation}
Here $M_h(\Phi(t))$ is evaluated on the physical grid values at
time $t$, and $\mathbf{1}$ is the constant grid function with
value one. The boundary traces are modified as
$\overline{\Phi}^\ell(t):=\Phi^\ell(t)-c_h(t)\mathbf{1}$ for
$\ell\in\{B,T\}$, so the trace relations are preserved. In the following analysis, $\overline{\Phi}$ is viewed as a modified exact solution and the corresponding error $\overline\Phi-\phi$ will be discussed.

Continuous total mass conservation and the composite trapezoidal
rule applied to $\Phi$ and $\partial_t\Phi$ give
$|c_h(t)|+|c_h'(t)|\le Ch^2$. Consequently,
$|c_h^n|\le Ch^2$ for $0\le n\le N_t$ and
$|\delta_t c_h^{n+1}|\le Ch^2$ for $0\le n<N_t$.
Since $M_h(\mathbf{1})=3$, it follows that
\begin{equation}\label{eq:corrected-mass}
M_h(\overline{\Phi}^n)
=M_h(\Phi^0)=M_h(\phi^0)=M_h(\phi^n),
\qquad 0\le n\le N_t.
\end{equation}

The mass-corrected exact solution satisfies the following discrete equations with
consistency residuals:
\begin{align}
\Dt\overline{\Phi}^{n+1}
&=\Delta_h\mu_e^{n+1}+\rho^{\Omega,n+1},
\label{eq:component-comparison}\\
\mu_e^{n+1}
&=-\varepsilon\Delta_h\overline{\Phi}^{n+1}
  +\varepsilon^{-1}F^{\prime}(\overline{\Phi}^{n})
+s_1(\overline{\Phi}^{n+1}-\overline{\Phi}^{n})
  +\sigma^{\Omega,n+1},\\
\overline{\Phi}_{\cdot,0}^{n+1}
&=\overline{\Phi}^{B,n+1},\qquad
  \overline{\Phi}_{\cdot,N}^{n+1}=\overline{\Phi}^{T,n+1},
\notag\\
(\mu_e^{n+1})_{\cdot,0}
&=\mu_e^{B,n+1},\qquad
  (\mu_e^{n+1})_{\cdot,N}=\mu_e^{T,n+1},\\
\Dt\overline{\Phi}^{B,n+1}
&=\Delta_h^x\mu_e^{B,n+1}
  +(\widetilde D_y\mu_e^{n+1})_{\cdot,0}+\rho^{B,n+1},\\
\mu_e^{B,n+1}
&=-\delta\kappa\Delta_h^x\overline{\Phi}^{B,n+1}
  -\varepsilon(\widetilde D_y\overline{\Phi}^{n+1})_{\cdot,0}
  +\delta^{-1}G^{\prime}(\overline{\Phi}^{B,n})
\notag\\
&\quad+s_2(\overline{\Phi}^{B,n+1}-\overline{\Phi}^{B,n})
  +\sigma^{B,n+1},\\
\Dt\overline{\Phi}^{T,n+1}
&=\Delta_h^x\mu_e^{T,n+1}
  -(\widetilde D_y\mu_e^{n+1})_{\cdot,N}+\rho^{T,n+1},\\
\mu_e^{T,n+1}
&=-\delta\kappa\Delta_h^x\overline{\Phi}^{T,n+1}
  +\varepsilon(\widetilde D_y\overline{\Phi}^{n+1})_{\cdot,N}
  +\delta^{-1}G^{\prime}(\overline{\Phi}^{T,n})
\notag\\
&\quad+s_2(\overline{\Phi}^{T,n+1}-\overline{\Phi}^{T,n})
  +\sigma^{T,n+1}.
\label{eq:component-comparison1}
\end{align}
The residuals satisfy
\begin{align*}
&\|\rho^{\Omega,n+1}\|_2,~\|\sigma^{\Omega,n+1}\|_2,~\|\Dt\sigma^{\Omega,n+1}\|_2,~\|\rho^{\ell,n+1}\|_{2,\Gamma},\\
&\|\sigma^{\ell,n+1}\|_{2,\Gamma}
,~\|\Dt\sigma^{\ell,n+1}\|_{2,\Gamma}
\le C(\Delta t+h^2),\qquad \ell\in\{B,T\}.
\end{align*}

	\subsection{Error estimates}
	\label{subsec:error-estimates}
Denote
	$
		e^n := \overline\Phi^n-\phi^n$
		for $ 0\le n\le N_t$ and
		$e_\mu^n := \mu_e^n-\mu^n$ for $1\le n\le N_t$.
    Superscripts $B$ and $T$ denote the corresponding physical traces.
By~\eqref{eq:corrected-mass}, $e^0=0$ and 
	$	e^n\in\Czero$, so~$
		e^{n+1}-e^n\in\Czero.
	$
From \eqref{eq.3.1}--\eqref{eq.3.6} and \eqref{eq:component-comparison}--\eqref{eq:component-comparison1}, we get the following error equations:
	\begin{align}
\Dt e^{n+1}
&=\Delta_h e_\mu^{n+1}+\rho^{\Omega,n+1},
\label{eq:bulk-evolution-error}\\
e_\mu^{n+1}
&=-\varepsilon\Delta_h e^{n+1}
  +\varepsilon^{-1}
   \bigl(F^{\prime}(\overline{\Phi}^{n})-F^{\prime}(\phi^n)\bigr)
+s_1(e^{n+1}-e^n)+\sigma^{\Omega,n+1},
\label{eq:bulk-chemical-error}\\
e_{\cdot,0}^{n+1}
&=e^{B,n+1},~e_{\cdot,N}^{n+1}=e^{T,n+1},~(e_\mu^{n+1})_{\cdot,0}
=e_\mu^{B,n+1},~(e_\mu^{n+1})_{\cdot,N}=e_\mu^{T,n+1},
\label{eq:bulk-evolution-error1}\\
\Dt e^{B,n+1}
&=\Delta_h^x e_\mu^{B,n+1}
  +(\widetilde D_y e_\mu^{n+1})_{\cdot,0}+\rho^{B,n+1},
\label{eq:bottom-evolution-error}\\
e_\mu^{B,n+1}
&=-\delta\kappa\Delta_h^x e^{B,n+1}
  -\varepsilon(\widetilde D_y e^{n+1})_{\cdot,0}
  +\delta^{-1}
   \bigl(G^{\prime}(\overline{\Phi}^{B,n})-G^{\prime}(\phi^{B,n})\bigr)
\notag\\
&\quad+s_2(e^{B,n+1}-e^{B,n})+\sigma^{B,n+1},
\label{eq:bottom-chemical-error}\\
\Dt e^{T,n+1}
&=\Delta_h^x e_\mu^{T,n+1}
  -(\widetilde D_y e_\mu^{n+1})_{\cdot,N}+\rho^{T,n+1},
\label{eq:top-evolution-error}\\
e_\mu^{T,n+1}
&=-\delta\kappa\Delta_h^x e^{T,n+1}
  +\varepsilon(\widetilde D_y e^{n+1})_{\cdot,N}
  +\delta^{-1}
   \bigl(G^{\prime}(\overline{\Phi}^{T,n})-G^{\prime}(\phi^{T,n})\bigr)
\notag\\
&\quad+s_2(e^{T,n+1}-e^{T,n})+\sigma^{T,n+1}.
\label{eq:top-chemical-error}
\end{align}
	
 For the negative-norm estimate, take the discrete inner products
of~\eqref{eq:bulk-evolution-error}, \eqref{eq:bottom-evolution-error},
and~\eqref{eq:top-evolution-error} with $v$, $v^B$, and $v^T$,
respectively, for $v\in\Cp$. Upon summation, the normal flux terms
cancel by discrete summation by parts and the trace relations, yielding
	\begin{equation}\label{eq:vector-errors}
		m_h(\Dt e^{n+1},v)
		=
		-a_h(e_\mu^{n+1},v)
		+m_h(\rho^{n+1},v),
	\end{equation}
	where the coupled evolution residual is defined by
	\begin{equation}\label{eq:coupled-residual}
		\rho_{i,j}^{n+1}
		:=
		\begin{cases}
			\rho_{i,j}^{\Omega,n+1},
			& 1\le j\le N-1,\\[2mm]
			\displaystyle
			\frac{(h/2)\rho_{i,0}^{\Omega,n+1}
				+\rho_i^{B,n+1}}
			{1+h/2},
			& j=0,\\[3mm]
			\displaystyle
			\frac{(h/2)\rho_{i,N}^{\Omega,n+1}
				+\rho_i^{T,n+1}}
			{1+h/2},
			& j=N.
		\end{cases}
	\end{equation}
	With this definition, it is obvious that
\begin{equation}\label{eq:combined-residual-bound}
		\rho^{n+1}\in\Czero,
		\qquad
		\|\rho^{n+1}\|_{0,h}\le C(\Delta t+h^2),
		\qquad 0\le n<N_t.
	\end{equation}
    To simplify the notation in the subsequent error analysis, define
$S_h(v)$, $\mathcal N^k(v)$, and $\mathcal R^{k+1}(v)$ for
$v\in\mathcal C_{\mathrm p,x}$ by
\begin{align*}
S_h(v)
&:= s_1\|v\|_2^2
  +s_2\sum_{\ell\in\{B,T\}}\|v^\ell\|_{2,\Gamma}^2,\\
\mathcal N^k(v)
&:= \varepsilon^{-1}
  \bigl\langle F^{\prime}(\overline{\Phi}^k)-F^{\prime}(\phi^k),v\bigr\rangle+\delta^{-1}\sum_{\ell\in\{B,T\}}
  \bigl\langle
  G^{\prime}(\overline{\Phi}^{\ell,k})-G^{\prime}(\phi^{\ell,k}),v^\ell
  \bigr\rangle_\Gamma,\\
\mathcal R^{k+1}(v)
&:= \langle \sigma^{\Omega,k+1},v\rangle
  +\sum_{\ell\in\{B,T\}}
  \langle \sigma^{\ell,k+1},v^\ell\rangle_\Gamma.
\end{align*}
	

\begin{theorem}[Preliminary error estimate in
	$\ell^\infty(0,T_f;H^{-1}_{h,\mathrm c})
	\cap \ell^2(0,T_f;H^1_{h,\mathrm c})$]
	\label{thm:preliminary-error}
Given smooth initial data $\Phi(\cdot,0)$, suppose that the exact
solution satisfies~\eqref{eq:regularity}. If $h$ and $\Delta t$ are sufficiently small and satisfy the linear
refinement condition $c_-h\le \Delta t\le c_+h$
(with fixed $0<c_-\le c_+$), then
	\begin{equation}\label{eq:preliminary-error}
		\|e^n\|_{-1,h,\mathrm c}
		+\left(\Delta t\sum_{k=0}^{n}|e^k|_{1,h}^2\right)^{1/2}
		\le C(\Delta t+h^2),\qquad 0\le n\le N_t,
	\end{equation}
	where $C>0$ is independent of $h$ and $\Delta t$.
\end{theorem}
	\begin{proof}
	To carry out the nonlinear error estimate, we make an $\ell^{\infty}$ assumption for the numerical error function at
	the previous time step  $t_n$:
		\begin{equation}\label{eq:old-time-bound}
			\|e^n\|_{\infty}\le\tfrac12.
		\end{equation}
		In turn, the $\ell^{\infty}$ bound for the numerical solution at $t_{n}$ becomes available
		\begin{align}\label{wq}
			\|\phi^n\|_{\infty}\leq\|\overline\Phi^n-e^{n}\|_{\infty}\leq\|\overline\Phi^n\|_{\infty}+\|e^{n}\|_{\infty}\leq M^*-1+Ch^2+\frac{1}{2}\leq  M^{*}.
		\end{align}
		The a priori assumption \eqref{eq:old-time-bound} will be recovered in the convergence estimate at the next time step, as
		will be demonstrated later.

		Taking $v=\Gh e^{n+1}$ in~\eqref{eq:vector-errors}
		and using the identity
		$\ah(\emu^{n+1},\Gh e^{n+1})
		=\ip{\emu^{n+1}}{e^{n+1}}$
		for the discrete inverse operator, we obtain
		\begin{equation}\label{exp-error-evolution-test}
			\ip{\Dt e^{n+1}}{\Gh e^{n+1}}
			=-\ip{\emu^{n+1}}{e^{n+1}}+\ip{\rho^{n+1}}{\Gh e^{n+1}}.
		\end{equation}
		Taking the discrete inner products of~\eqref{eq:bulk-chemical-error},
\eqref{eq:bottom-chemical-error}, and~\eqref{eq:top-chemical-error}
with $-e^{n+1}$, $-e^{B,n+1}$, and $-e^{T,n+1}$, respectively,
 summing the resulting identities, and using   Lemma~\ref{lemma2.1} and the trace relations, we deduce
\begin{align}
-m_h(e_\mu^{n+1},e^{n+1})
=&-\varepsilon\|\nabla_h e^{n+1}\|_2^2
  -\delta\kappa\sum_{\ell\in\{B,T\}}
    \|D_xe^{\ell,n+1}\|_{2,\Gamma}^2 -\mathcal N^n(e^{n+1})
  \notag\\
&-\frac12\bigl(S_h(e^{n+1})-S_h(e^n)
                   +S_h(e^{n+1}-e^n)\bigr)
-\mathcal R^{n+1}(e^{n+1}).
\label{exp-error-chemical-test}
\end{align}
        Combining~\eqref{exp-error-evolution-test} with
\eqref{exp-error-chemical-test} and then applying the polarization
identity to the time-difference yields
\begin{align}
&\frac{\|e^{n+1}\|_{-1,h,\mathrm c}^2
       -\|e^n\|_{-1,h,\mathrm c}^2
       +\|e^{n+1}-e^n\|_{-1,h,\mathrm c}^2}{2\Delta t}
 +k_0|e^{n+1}|_{1,h}^2
 \notag\\
&\quad+\frac12\bigl(S_h(e^{n+1})-S_h(e^n)
                    +S_h(e^{n+1}-e^n)\bigr)
 \notag\\
&\le -\mathcal N^n(e^{n+1})-\mathcal R^{n+1}(e^{n+1})
     +m_h(\rho^{n+1},\Gh e^{n+1}),
\label{exp-error-exact-energy}
\end{align}
where $k_0:=\min\{\varepsilon,\delta\kappa\}>0$.

Using the maximum-norm bound for $\overline{\Phi}^n$ from the modified exact solution in~\eqref{eq:correction-discrete-values} and that for
$\phi^n$ in~\eqref{wq}, together with~\eqref{eq:negative-basic-bounds}
and Young's inequality, we obtain
\begin{align}
-\mathcal N^n(e^{n+1})
&\le k_1\bigl(3(M^*)^2+1\bigr)    
{\bigl(    
\|e^n\|_{-1,h,\mathrm c}|e^n|_{1,h}    
+\|e^{n+1}\|_{-1,h,\mathrm c}|e^{n+1}|_{1,h}\bigr)}    
\notag\\
&\le \frac{k_0}{8}{\bigl(|e^n|_{1,h}^2+|e^{n+1}|_{1,h}^2\bigr)}    
+\frac{2k_1^2\bigl(3(M^*)^2+1\bigr)^2}{k_0}    
{\bigl(\|e^n\|_{-1,h,\mathrm c}^2      
+\|e^{n+1}\|_{-1,h,\mathrm c}^2\bigr)},
\label{eq:nonlinear-energy-bound}
\end{align}
where $k_1:=\max\{(2\varepsilon)^{-1},(2\delta)^{-1}\}$.
		To bound the truncation error term on the right-hand side of~\eqref{exp-error-exact-energy},
		we combine the residual estimates with the discrete bulk-boundary
		Poincar\'e inequality and then apply Young's inequality to obtain
\begin{align}
-\mathcal R^{n+1}(e^{n+1})
  +m_h(\rho^{n+1},\Gh e^{n+1})
 \le \frac{k_0}{8}|e^{n+1}|_{1,h}^2+C(\Delta t+h^2)^2.
\label{eq:residual-energy-bound}
\end{align}
Substituting~\eqref{eq:nonlinear-energy-bound}
and~\eqref{eq:residual-energy-bound} into~\eqref{exp-error-exact-energy}
and dropping the non-negative increment terms yield
\begin{align}
&\frac{\|e^{n+1}\|_{-1,h,\mathrm c}^2
      -\|e^n\|_{-1,h,\mathrm c}^2}{2\Delta t}
 +\frac{3k_0}{4}|e^{n+1}|_{1,h}^2
 +\frac12\bigl(S_h(e^{n+1})-S_h(e^n)\bigr)
 \notag\\
\le& \frac{k_0}{8}|e^n|_{1,h}^2
 +\frac{2k_1^2\bigl(3(M^*)^2+1\bigr)^2}{k_0}
  \sum_{j=n}^{n+1}\|e^j\|_{-1,h,\mathrm c}^2
 +C(\Delta t+h^2)^2.
\label{eq:negative-norm-step}
\end{align}
Multiplying~\eqref{eq:negative-norm-step} by \(2\Delta t\),
	summing over \(k=0,\ldots,n\), and using \(e^0=0\) give
		\begin{equation}\label{eq:negative-norm-summed}
		\|e^{n+1}\|_{-1,h,\mathrm c}^2
		+\frac{5k_0\Delta t}{2}
		\sum_{k=0}^{n}|e^{k+1}|_{1,h}^2
		\le C\Delta t\sum_{k=0}^{n}\|e^k\|_{-1,h,\mathrm c}^2
		+CT_f(\Delta t+h^2)^2,
		\end{equation}
	where \(0<\Delta t<\Delta t_0\) and
	$
	\Delta t_0:=\frac{k_0}{8k_1^2\bigl(3(M^*)^2+1\bigr)^2}.
	$ Subsequently, an
	application of the discrete Gronwall inequality results in the desired convergence estimate:
\begin{align}\label{eq:conditional-error}
\|e^{n+1}\|_{-1,h,\mathrm c}^2
			+\Delta t\sum_{k=0}^{n}|e^{k+1}|_{1,h}^2
			\le C(\Delta t+h^2)^2,
		\end{align}
		where $C>0$ is independent of $h$ and $\Delta t$.
		
		Moreover, the a priori bound~\eqref{eq:old-time-bound} must be
		recovered at \(t_{n+1}\) to close the induction. Under the refinement
		condition \(c_-h\le\Delta t\le c_+h\), the inverse
		inequality~\eqref{eq:inverse-inequality} with \(\alpha=1/4\) and the
		error estimate~\eqref{eq:conditional-error} give
\begin{align}\label{eq:bootstrap}
    \|e^{n+1}\|_\infty
    &\le C_{1/4}h^{-1/4}|e^{n+1}|_{1,h}
    \le C_0h^{-1/4}\frac{\Delta t+h^2}{\sqrt{\Delta t}}
    \notag\\
    &\le C_0\left(\sqrt{c_+}\,h^{1/4}
    +c_-^{-1/2}h^{5/4}\right)
    \le\tfrac12,
\end{align}
where $C_0>0$ is independent of $h$ and $\Delta t$.

As an important consequence of this convergence result, the $\ell^{\infty}$ stability of the numerical solution
can be established. Specifically, for a sufficiently small $\Delta t$, we have\begin{equation}\label{eq-3.44}
    \|\phi^n\|_\infty
    \le\|\Phi^n\|_\infty+|c_h^n|+\|e^n\|_\infty
    \le(M^*-1)+\tfrac12+\tfrac12=M^*,
    \quad 0\le n\le N_t.
\end{equation}
	\end{proof}

Based on the above error estimate in the negative norm, we further
conduct the error analysis in the discrete $H^1_{h,\mathrm c}$ norm.

\begin{theorem}[Error estimates in
	$\ell^\infty(0,T_f;H^1_{h,\mathrm c})$]
	\label{thm:error}
	Under the assumptions of Theorem~\ref{thm:preliminary-error},
	the error $e^n$ satisfies, for sufficiently small $h$,
	\begin{equation}\label{eq:main-error}
		\|e^n\|_{1,h}
		\le C(\Delta t+h^2),\qquad 0\le n\le N_t.
	\end{equation}
	Since $\|\overline{\Phi}^n-\Phi^n\|_{1,h}\le Ch^2$,
	the triangle inequality gives
	\begin{equation}\label{eq:original-error-estimate}
		\|\Phi^n-\phi^n\|_{1,h}
		\le C(\Delta t+h^2),\qquad 0\le n\le N_t,
	\end{equation}
	where $C>0$ is independent of $h$ and $\Delta t$.
\end{theorem}
	\begin{proof}
		Take $v=\Gh(e^{n+1}-e^n)$ in~\eqref{eq:vector-errors} and add
the identities obtained by taking the discrete inner products
of~\eqref{eq:bulk-chemical-error}, \eqref{eq:bottom-chemical-error},
and~\eqref{eq:top-chemical-error} with $-(e^{n+1}-e^n)$,
$-(e^{B,n+1}-e^{B,n})$, and $-(e^{T,n+1}-e^{T,n})$, respectively.
The normal boundary terms cancel by discrete summation by parts
and the trace relations. After polarizing the bulk and boundary
gradient terms and summing over $k=0,\ldots,n$, use $e^0=0$ and
drop the non-negative stabilization terms to obtain
\begin{align}
&\frac{1}{\Delta t}\sum_{k=0}^{n}
  \|e^{k+1}-e^k\|_{-1,h,\mathrm c}^{2}
  +\frac{k_0}{2}|e^{n+1}|_{1,h}^{2}
  +\frac{k_0}{2}\sum_{k=0}^{n}|e^{k+1}-e^k|_{1,h}^{2}
  \notag\\
&\qquad\le \sum_{k=0}^{n}
  \Bigl[
    m_h\bigl(\rho^{k+1},\Gh(e^{k+1}-e^k)\bigr)
    -\mathcal N^k(e^{k+1}-e^k)
    -\mathcal R^{k+1}(e^{k+1}-e^k)
  \Bigr].
\label{eq:fine-energy-identity}
\end{align}
To estimate the nonlinear terms involving $F^{\prime}$ and $G^{\prime}$, define
\[
P_a(z):=\frac12(3a^2-1)z^2-az^3+\frac14z^4.
\]
Since $F^{\prime}(r)=G^{\prime}(r)=r^3-r$ and $\phi^k=\overline{\Phi}^k-e^k$,
direct expansion of the bulk term gives
\[
-\sum_{k=0}^{n}
\bigl\langle F^{\prime}(\overline{\Phi}^k)-F^{\prime}(\phi^k),
e^{k+1}-e^k\bigr\rangle
=\Lambda_1+\Lambda_2,
\]
where
\begin{align*}
\Lambda_1
&=\sum_{k=0}^{n}\left\langle
  \frac12\bigl(3(\phi^k)^2-1\bigr)
  -\phi^k(e^{k+1}-e^k)
  +\frac14(e^{k+1}-e^k)^2,\,
  (e^{k+1}-e^k)^2
  \right\rangle,\\
\Lambda_2
&=\sum_{k=0}^{n}
  \bigl\langle P_{\overline{\Phi}^k}(e^k)
  -P_{\overline{\Phi}^k}(e^{k+1}),1\bigr\rangle.
\end{align*}
The uniform  bounds on $\overline{\Phi}^k$ and $e^k$
at all time levels imply that the coefficient in $\Lambda_1$ is
uniformly bounded. Hence
\[
|\Lambda_1|
\le C\sum_{k=0}^{n}\|e^{k+1}-e^k\|_2^2.
\]

For $\Lambda_2$, the formula for $P_a$ and the bound
$\|\overline{\Phi}^{k+1}-\overline{\Phi}^k\|_\infty\le C\Delta t$
give the pointwise estimate
\begin{align*}
\left|P_{\overline{\Phi}^{k+1}}(e^{k+1})
      -P_{\overline{\Phi}^{k}}(e^{k+1})\right|
=
 |\overline{\Phi}^{k+1}-\overline{\Phi}^{k}|\,|e^{k+1}|^2
 \left|\frac32(\overline{\Phi}^{k+1}+\overline{\Phi}^{k})
       -e^{k+1}\right|
 \le C\Delta t\,|e^{k+1}|^2.
\end{align*}
Adding and subtracting $P_{\overline{\Phi}^{k+1}}(e^{k+1})$
in each summand and using $e^0=0$ and $P_a(0)=0$ yield
\begin{align*}
\Lambda_2
&=-\bigl\langle P_{\overline{\Phi}^{n+1}}(e^{n+1}),1\bigr\rangle+\sum_{k=0}^{n}
 \bigl\langle P_{\overline{\Phi}^{k+1}}(e^{k+1})
 -P_{\overline{\Phi}^{k}}(e^{k+1}),1\bigr\rangle\\
&\le-\bigl\langle P_{\overline{\Phi}^{n+1}}(e^{n+1}),1\bigr\rangle
 +C\Delta t\sum_{k=0}^{n}\|e^{k+1}\|_2^2.
\end{align*}
The same estimates hold on both boundary traces. Using
$P_a(z)\ge -z^2/2$ for the terminal polynomial terms gives the
first inequality below. The second follows from
\eqref{eq:negative-basic-bounds}, Young's inequality, the discrete
Poincar\'e inequality, and Theorem~\ref{thm:preliminary-error}:
\begin{align}
-\sum_{k=0}^{n}\mathcal N^k(e^{k+1}-e^k)
&\le k_1\zn{e^{n+1}}^2
 +C\Delta t\sum_{k=0}^{n}\zn{e^{k+1}}^2
 +C\sum_{k=0}^{n}\zn{e^{k+1}-e^k}^2
 \notag\\
&\le \frac{k_0}{16}|e^{n+1}|_{1,h}^2
 +\frac{1}{4\Delta t}\sum_{k=0}^{n}
   \|e^{k+1}-e^k\|_{-1,h,\mathrm c}^2
 +C(\Delta t+h^2)^2.
\label{eq:nonlinear-time-sum}
\end{align}

	We next estimate the residual terms
in~\eqref{eq:fine-energy-identity} as follows:
\begin{align}
&\sum_{k=0}^{n}\Bigl[
 m_h\bigl(\rho^{k+1},\Gh(e^{k+1}-e^k)\bigr)
 -\mathcal R^{k+1}(e^{k+1}-e^k)
 \Bigr]\notag\\
=&\sum_{k=0}^{n}
 m_h\bigl(\rho^{k+1},\Gh(e^{k+1}-e^k)\bigr)
 -\mathcal R^{n+1}(e^{n+1})
 +\sum_{k=1}^{n}
 \bigl(\mathcal R^{k+1}-\mathcal R^k\bigr)(e^k)
 \notag\\
\le&
 \frac{1}{4\Delta t}\sum_{k=0}^{n}
 \|e^{k+1}-e^k\|_{-1,h,\mathrm c}^{2}
 +\frac{k_0}{16}\an{e^{n+1}}^2
 +C(\Delta t+h^2)^2.
\label{eq:fine-residual-bound}
\end{align}
Combining~\eqref{eq:nonlinear-time-sum}
and~\eqref{eq:fine-residual-bound}
with~\eqref{eq:fine-energy-identity}, we can get
\[
|e^{n+1}|_{1,h}^2\le C(\Delta t+h^2)^2.
\]
Since $e^{n+1}\in\Czero$, the discrete bulk-boundary
Poincar\'e inequality gives
\begin{equation}\label{eq:fine-comparison}
\|e^{n+1}\|_{1,h}\le C(\Delta t+h^2).
\end{equation}
Finally, \eqref{eq:original-error-estimate} follows directly from
the triangle inequality applied to
$\Phi^n-\phi^n=(\Phi^n-\overline{\Phi}^n)+e^n$,
together with the mass-correction bound and~\eqref{eq:main-error}.
	\end{proof}

 For notational simplicity, $C$ in the above convergence analysis denotes a generic positive constant and it is independent of the mesh size $h$ and the time step $\Delta t$.   

\section{Energy stability analysis} \label{secEner}
In this section,
	we establish dissipation of the original discrete free energy
under explicit sufficient conditions on the stabilization parameters.
In contrast to analyses based on globally bounded potential second
derivatives~\cite{Bao2021CMS,bao2021numerical}, we use the numerical
maximum-norm bound proved in Section~\ref{sec:error} to control
the polynomial nonlinearities, without a cut-off or a global
Lipschitz assumption on $F^{\prime}$ and $G^{\prime}$.
The result holds under the stated regularity and linear refinement
assumptions, with sufficiently small $h$.

	\begin{theorem}\label{TH-5.1}
Suppose that $s_1$ and $s_2$ satisfy		
		\begin{equation*}			
			s_1\geq\frac{3(M^*)^{2}-1}{2\varepsilon}, \quad s_2\geq\frac{3(M^*)^{2}-1}{2\delta}.		
		\end{equation*}		
		Then, the proposed scheme \eqref{eq.3.1}--\eqref{eq.3.6} is energy stable, satisfying the following discrete energy dissipation law for all $0 \leq n \leq N_t$:		
		\begin{equation}\label{er-5.2}
    E_h(\phi^{n+1})+\Delta t\left(
    \|\nabla_h\mu^{n+1}\|_2^2
    +\sum_{\ell\in\{B,T\}}\|D_x\mu^{\ell,n+1}\|_{2,\Gamma}^2
    \right)\le E_h(\phi^n),
\end{equation}		
		where the discrete energy functional $E_{h}(\phi)$ is defined as 		
		\begin{align*}
		    E_h(\phi):={}&\frac{1}{4\varepsilon}\|\phi^2-1\|_2^2
		    +\frac{\varepsilon}{2}\|\nabla_h\phi\|_2^2+\sum_{\ell\in\{B,T\}}\left(
		    \frac{1}{4\delta}\|(\phi^\ell)^2-1\|_{2,\Gamma}^2
		    +\frac{\delta\kappa}{2}\|D_x\phi^\ell\|_{2,\Gamma}^2
		    \right).
		\end{align*}		
		Consequently, we have $E_{h}(\phi^{n}) \leq E_{h}(\phi^{0})$ for all $1 \leq n \leq N_t$.	
	\end{theorem}

\begingroup
\begin{proof}
Taking the discrete inner products of~\eqref{eq.3.1},
\eqref{eq.3.3}, and~\eqref{eq.3.5} with $\Delta t\,\mu^{n+1}$,
$\Delta t\,\mu^{B,n+1}$, and $\Delta t\,\mu^{T,n+1}$,
respectively, we sum the resulting identities. The normal flux
terms cancel by Lemma~\ref{lemma2.1} and the trace relations
in~\eqref{eq.3.11}, giving
\begin{equation}\label{eq:energy-stability-evolution}
m_h(\phi^{n+1}-\phi^n,\mu^{n+1})
=-\Delta t\,a_h(\mu^{n+1},\mu^{n+1}).
\end{equation}
	A straightforward algebraic expansion of the nonlinear terms yields
\begin{align*}
(b^3-b)(a-b)
=\tfrac14\bigl((a^2-1)^2-(b^2-1)^2\bigr)-\tfrac14\bigl((a+b)^2+2b^2-2\bigr)(a-b)^2.
\end{align*}
Taking the discrete inner products of~\eqref{eq.3.2},
\eqref{eq.3.4}, and~\eqref{eq.3.6} with $\phi^{n+1}-\phi^n$,
$\phi^{B,n+1}-\phi^{B,n}$, and $\phi^{T,n+1}-\phi^{T,n}$,
respectively, followed by summation and application
of~\eqref{1949} and~\eqref{eq.3.11}, yields
\begin{align}
&m_h(\phi^{n+1}-\phi^n,\mu^{n+1})
\notag\\
\ge& E_h(\phi^{n+1})-E_h(\phi^n)
+\left\langle
s_1-\frac{(\phi^{n+1}+\phi^n)^2+2(\phi^n)^2-2}{4\varepsilon},
(\phi^{n+1}-\phi^n)^2
\right\rangle
\notag\\
&+\sum_{\ell\in\{B,T\}}\left\langle
s_2-\frac{(\phi^{\ell,n+1}+\phi^{\ell,n})^2
          +2(\phi^{\ell,n})^2-2}{4\delta},
(\phi^{\ell,n+1}-\phi^{\ell,n})^2
\right\rangle_\Gamma.
\label{eq:energy-stability-lower-bound}
\end{align}

Therefore, the maximum-norm bound~\eqref{eq-3.44} and the
		stated sufficient conditions on $s_1,s_2$ ensure that
\begin{align*}
\max_{\substack{0\le i<N\\0\le j\le N}}
\left\{
\frac{(\phi_{i,j}^{n+1}+\phi_{i,j}^{n})^2
      +2(\phi_{i,j}^{n})^2-2}{4\varepsilon}
\right\}
&\le \frac{3(M^*)^2-1}{2\varepsilon}\le s_1,\\
\max_{\substack{\ell\in\{B,T\}\\0\le i<N}}
\left\{
\frac{(\phi_i^{\ell,n+1}+\phi_i^{\ell,n})^2
      +2(\phi_i^{\ell,n})^2-2}{4\delta}
\right\}
&\le \frac{3(M^*)^2-1}{2\delta}\le s_2.
\end{align*}
Thus, both increment terms on the right-hand side
of~\eqref{eq:energy-stability-lower-bound} are nonnegative.
Combining~\eqref{eq:energy-stability-evolution}
and~\eqref{eq:energy-stability-lower-bound}, we obtain
\[
E_h(\phi^{n+1})-E_h(\phi^n)
\le -\Delta t\,a_h(\mu^{n+1},\mu^{n+1}).
\]
By the definition of $a_h$, this gives~\eqref{er-5.2}.
\end{proof}
\endgroup

\section{Numerical experiments}\label{sec:numerical-experiments}
 
 In this section, some numerical experiments are
carried out to test the convergence order, verify the theoretical properties such as total
mass conservation and energy dissipation and observe the mass exchange between
the bulk and boundary.

\begingroup
\subsection{Convergence test}
To assess spatial convergence, we test
scheme~\eqref{eq.3.1}--\eqref{eq.3.6} with the time step
$\Delta t=0.001h^2$, where $h$ is the mesh spacing. We set
$\varepsilon=\delta=0.2$, $\kappa=1$, and $s_1=s_2=50$, and take
$\phi^0(x,y)=0.8\cos(4\pi x)\cos(4\pi y)$. Following the Cauchy difference approach in~\cite{xu2026stable},
we compare solutions at the final time $T_f=0.001$ on successive
meshes with coarse spacing $h_c$ and fine spacing $h_f=h_c/2$.
After restricting the fine-grid values to the coarse grids,
we denote by $E_{h_c,h_f}$ the sum of the discrete $\ell^2$ norms
of the differences in the bulk and on the two boundaries.
\par
\endgroup

\begin{table}[H]
    \centering
    \caption{Bulk--boundary Cauchy differences
        and observed convergence orders.}
    \label{tab:the whole_convergence}
    \begin{tabular*}{0.88\textwidth}{@{\extracolsep{\fill}}cccc@{}}
        \toprule
        $h_c$ & $h_f$ & $E_{h_c,h_f}$ & Order \\
        \midrule
        $1/16$  & $1/32$  & $8.9000\times10^{-3}$ & -- \\
        $1/32$  & $1/64$  & $1.9000\times10^{-3}$ & $2.2278$ \\
        $1/64$  & $1/128$ & $4.7669\times10^{-4}$ & $1.9949$ \\
        $1/128$ & $1/256$ & $1.2569\times10^{-4}$ & $1.9232$ \\
        \bottomrule
    \end{tabular*}
\end{table}
In Table~\ref{tab:the whole_convergence}, the Cauchy differences
between different meshes are presented, and an approximately
second-order convergence rate is observed, which agrees well with
the theoretical result.

\subsection{Observation on mass exchange (bulk mass decreases and boundary mass increases)}
\begin{figure}[htbp]
    \centering
    \includegraphics[width=0.31\linewidth]{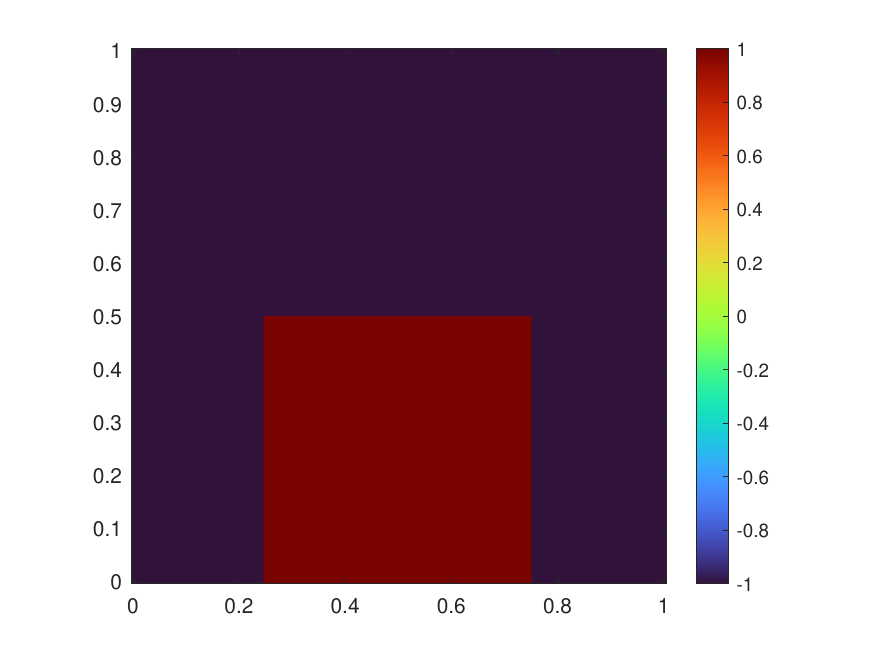}\hfill
    \includegraphics[width=0.31\linewidth]{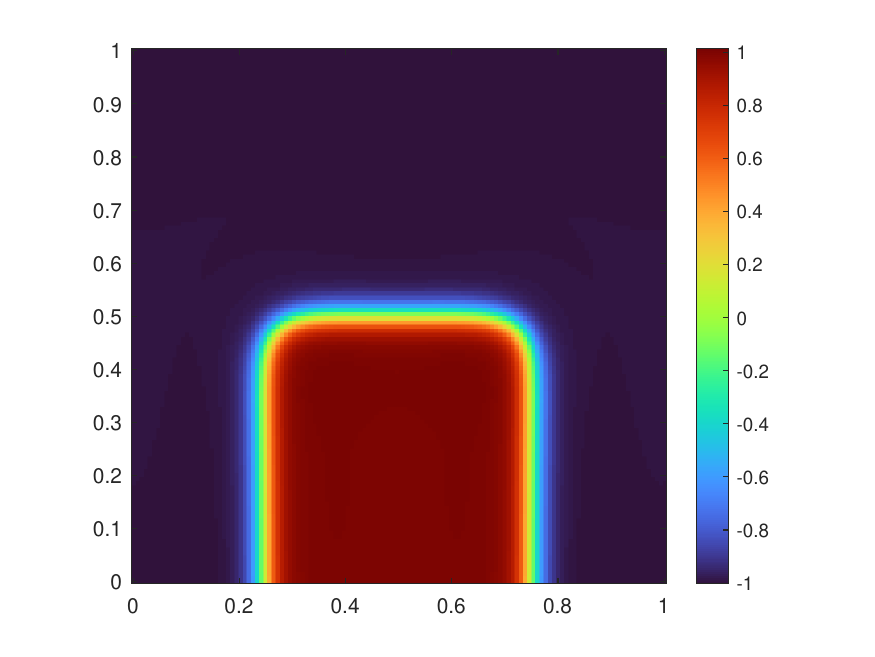}\hfill
    \includegraphics[width=0.31\linewidth]{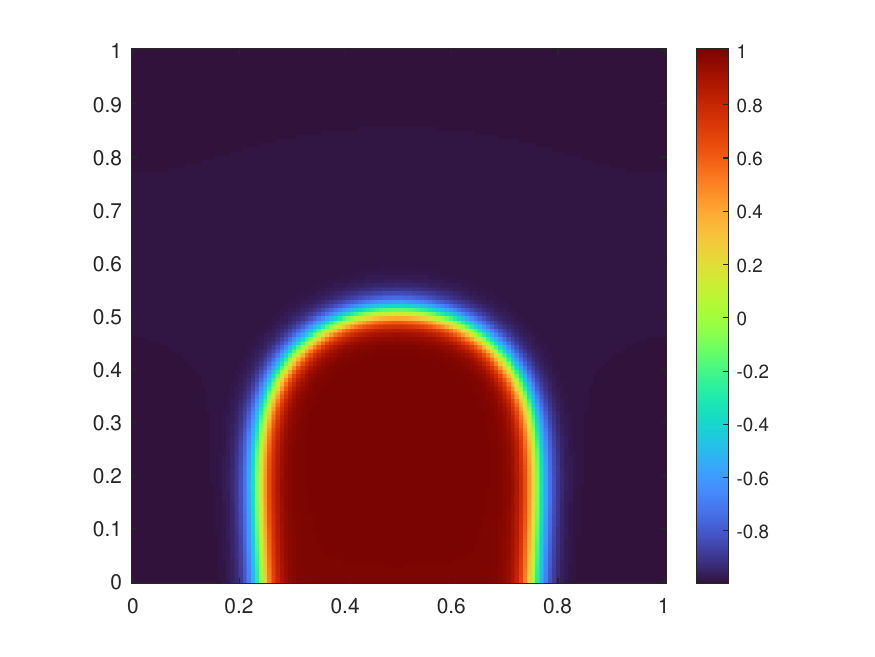}
    \par\medskip
    \includegraphics[width=0.31\linewidth]{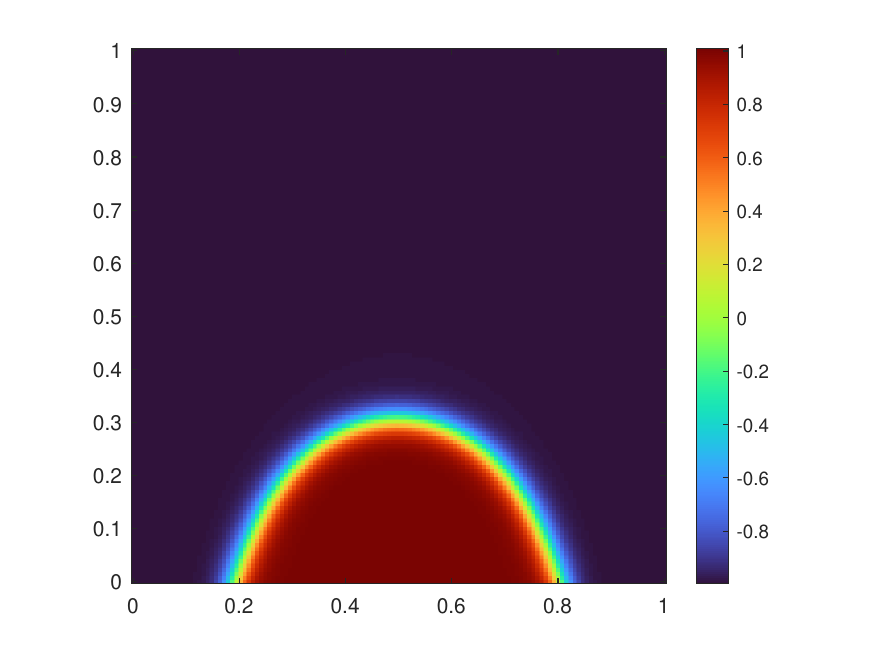}\hfill
    \includegraphics[width=0.31\linewidth]{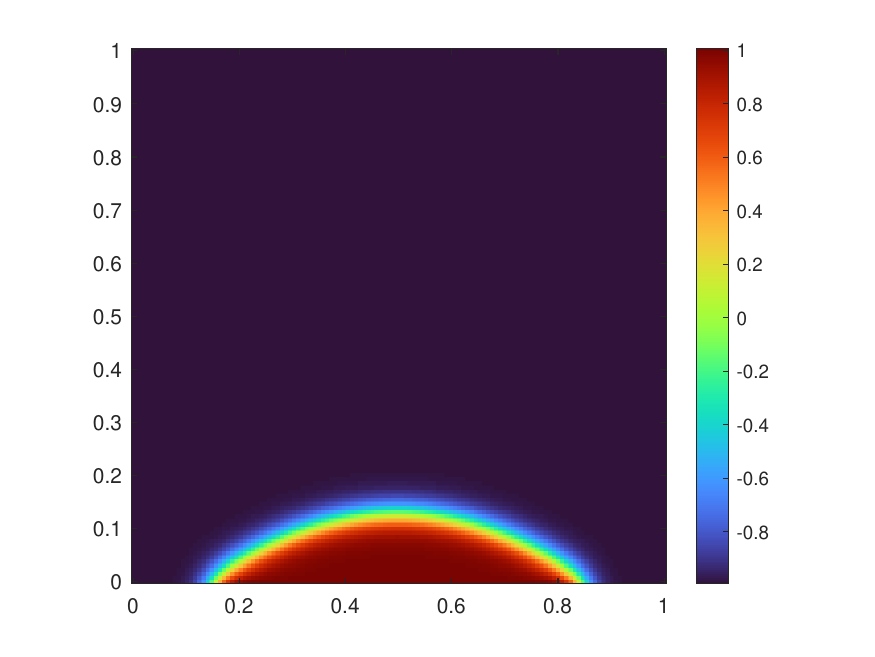}\hfill
    \includegraphics[width=0.31\linewidth]{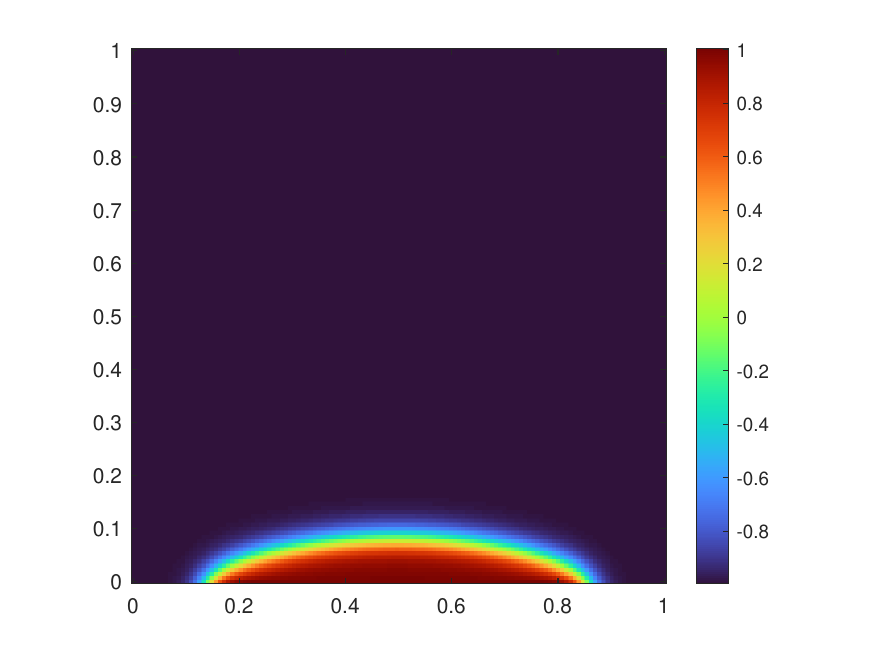}
    \caption{{}{Numerical results of the phase-field variable $\phi$ at
        $t=0$, $0.001$,  $0.01$, 
        $0.1$, $0.2$, $0.4$.}}
    \label{fig0061}
\end{figure}

\begin{figure}[htbp]
    \centering
    \includegraphics[width=0.46\linewidth]{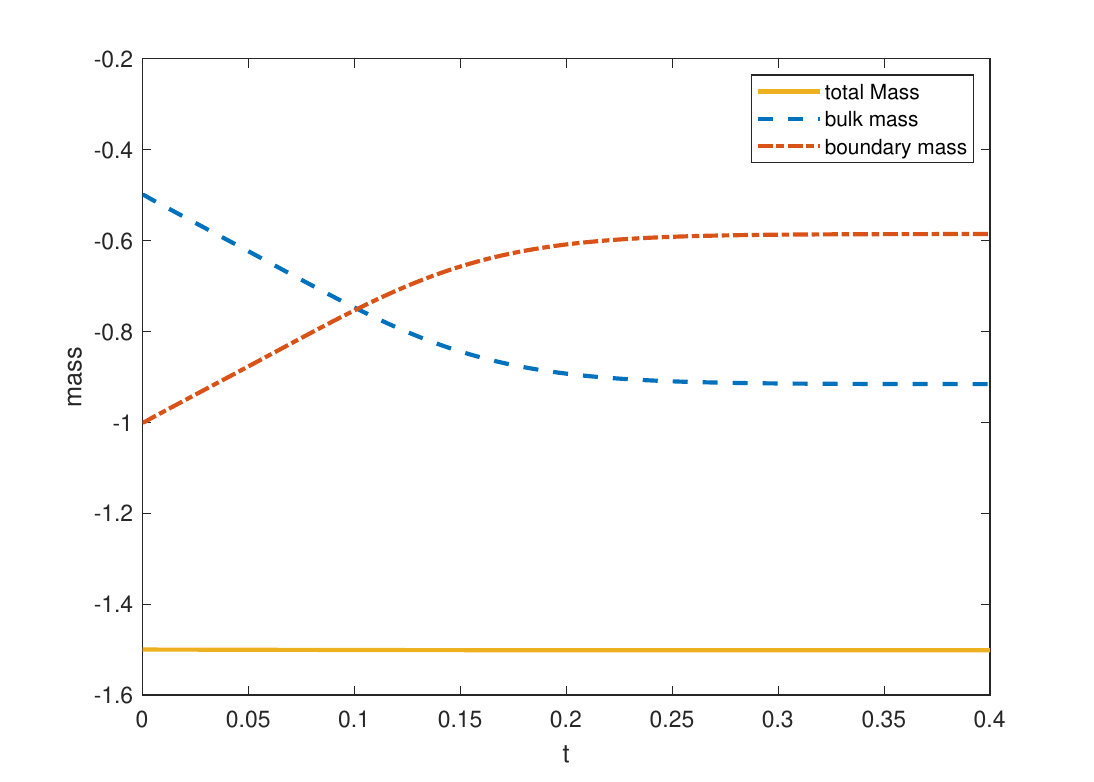}\hfill
    \includegraphics[width=0.48\linewidth]{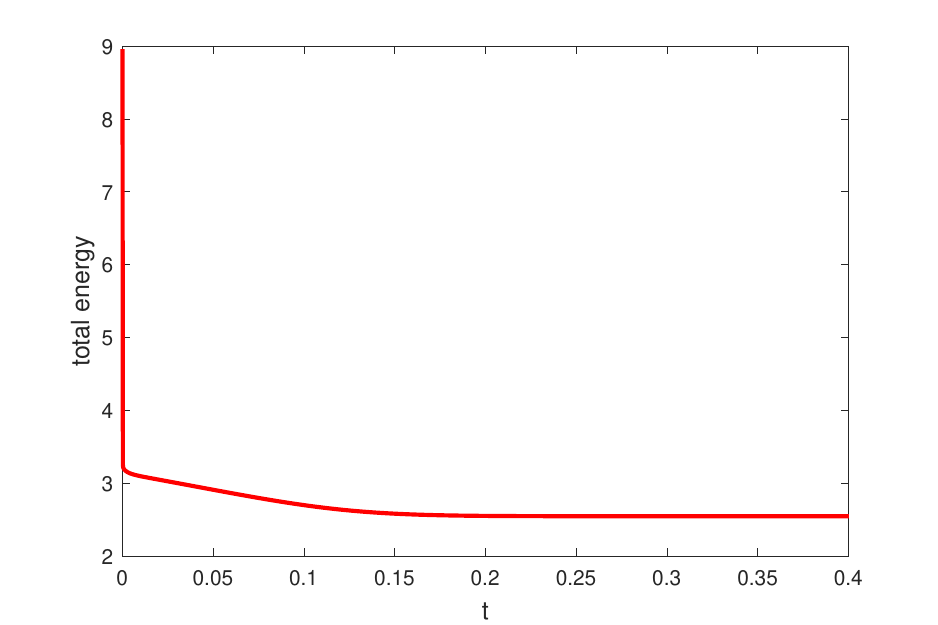}
    \caption{{Mass evolution (left) and discrete
        energy dissipation (right) of the GMS model.}}
    \label{fig_mass_energy3}
\end{figure}

The parameters are $\varepsilon=\delta=0.02$, $\kappa=1$, and
$s_1=s_2=40$. The simulation is run to $T_f=0.4$ with $h=1/128$
and $\Delta t=2\times10^{-4}$. The initial phase field is set to $1$ on a square of side length
$0.5$ centered at $(0.5,0.25)$ and to $-1$ elsewhere in
$\overline{\Omega}=[0,1]^2$.
Figure~\ref{fig0061} shows that the corners of the initially square
droplet become round as it spreads along the bottom boundary, approaching
a circular-cap shape with a small contact angle. If we directly compare the phase at $t=0$ and $t=0.2$,  the contact interval is obviously enlarged, as a result of mass exchange between the bulk and boundary. In Figure~\ref{fig_mass_energy3}, it is observed that the  bulk mass decreases and the boundary mass increases, while the discrete total mass is conserved. This phenomenon  agrees with the theoretical results in~\eqref{gme-3.8}. Also we  find a rapid decay of the energy at an early stage and then it decreases slowly until it becomes almost flat, which is reasonable for the gradient flow problems.

\newpage
\subsection{Observation on mass exchange (bulk mass increases and boundary mass decreases)}
\begin{figure}[htbp]
		\centering
		\begin{minipage}{0.31\linewidth}\centering\includegraphics[width=\linewidth]{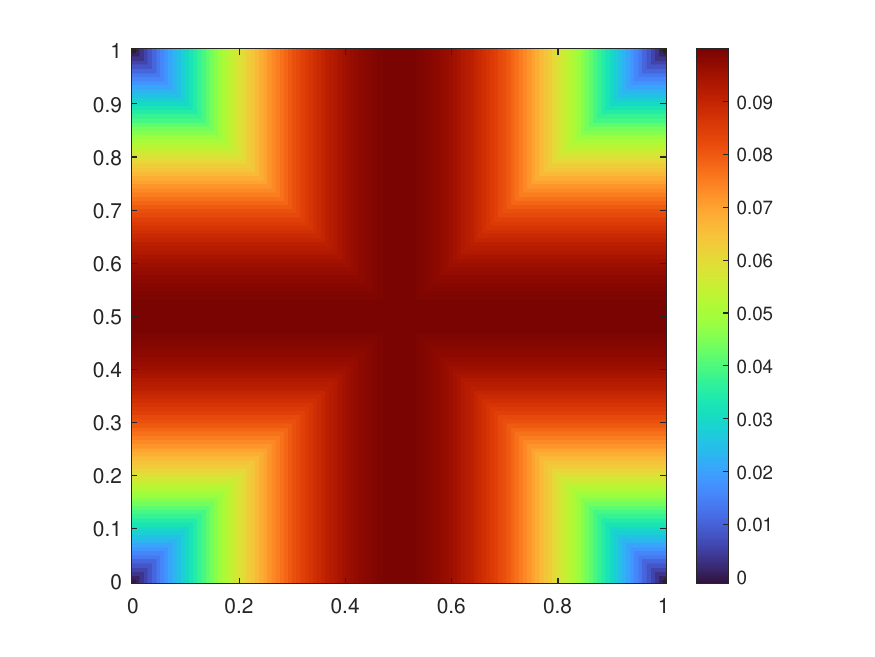}\end{minipage}\hfill
		\begin{minipage}{0.31\linewidth}\centering\includegraphics[width=\linewidth]{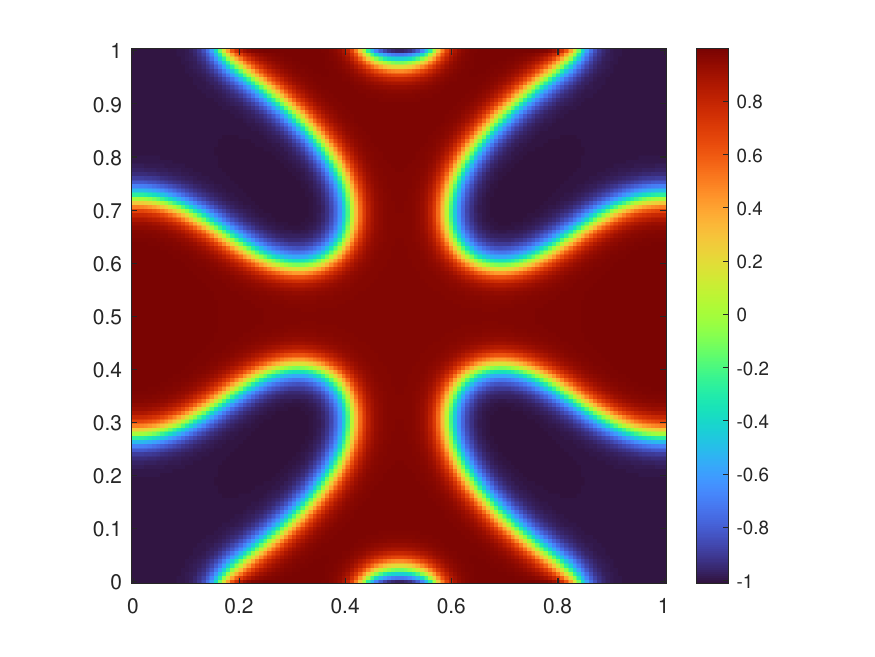}\end{minipage}\hfill
		\begin{minipage}{0.31\linewidth}\centering\includegraphics[width=\linewidth]{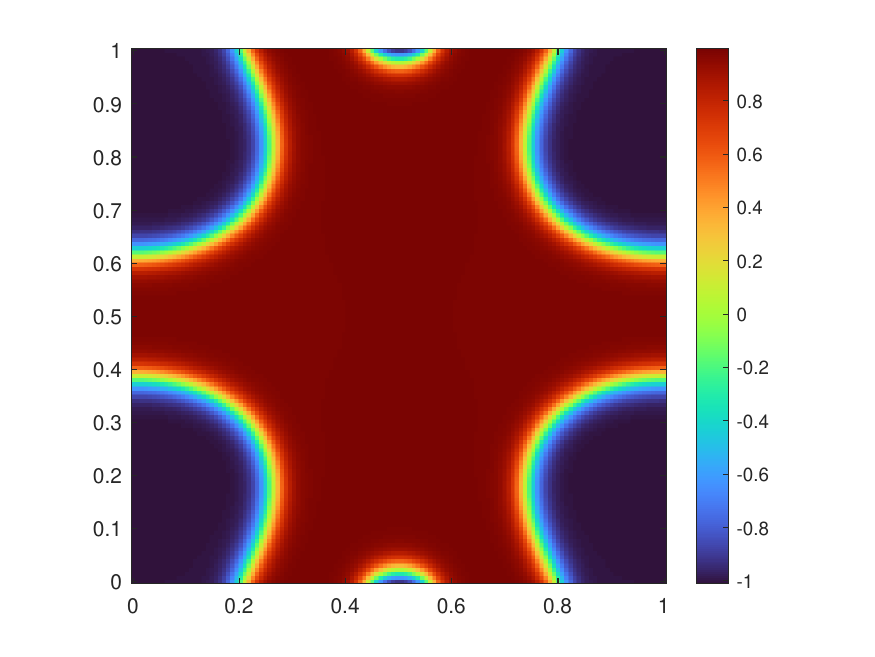}\end{minipage}\\[0.2cm]
		\begin{minipage}{0.31\linewidth}\centering\includegraphics[width=\linewidth]{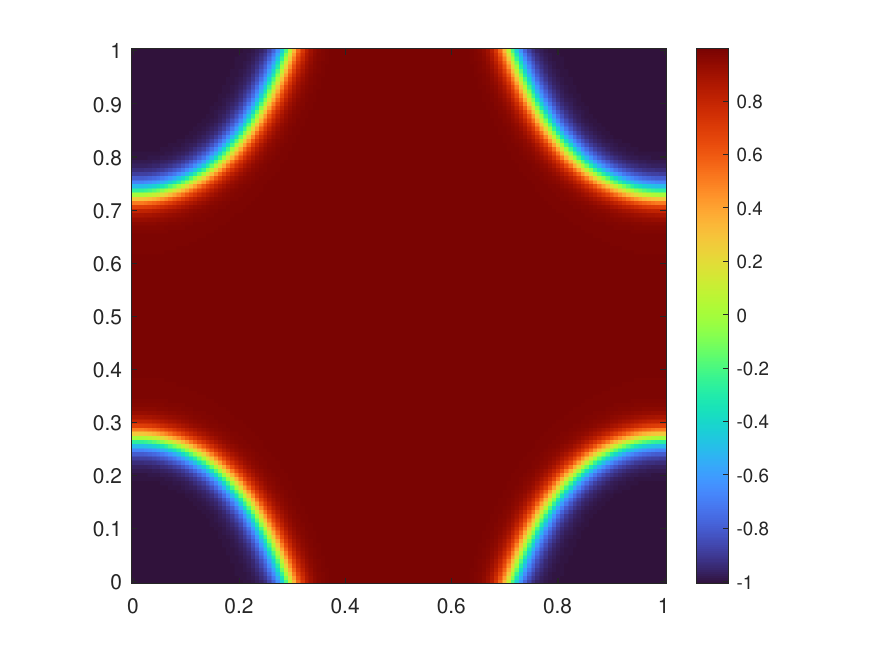}\end{minipage}\hfill
		\begin{minipage}{0.31\linewidth}\centering\includegraphics[width=\linewidth]{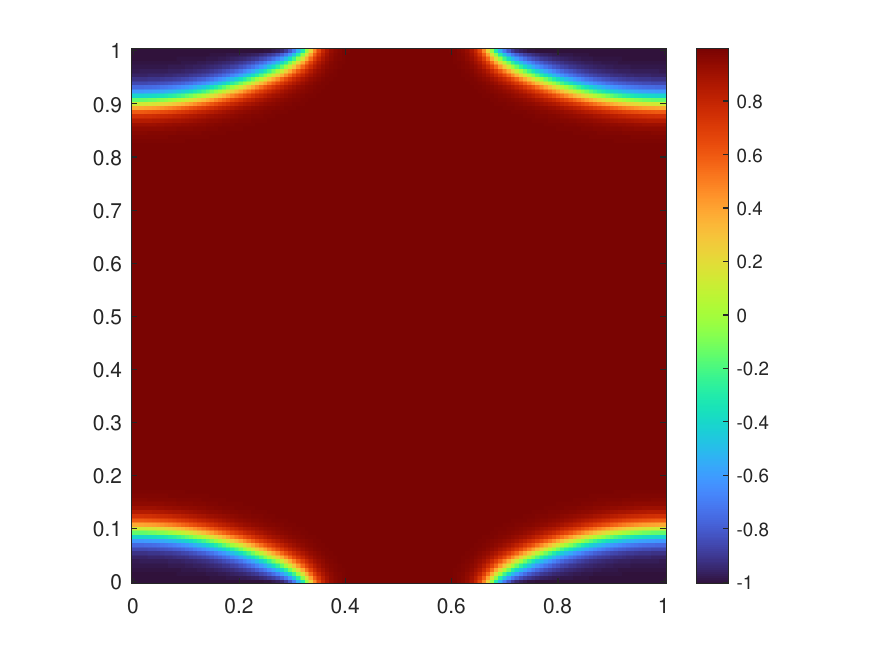}\end{minipage}\hfill
		\begin{minipage}{0.31\linewidth}\centering\includegraphics[width=\linewidth]{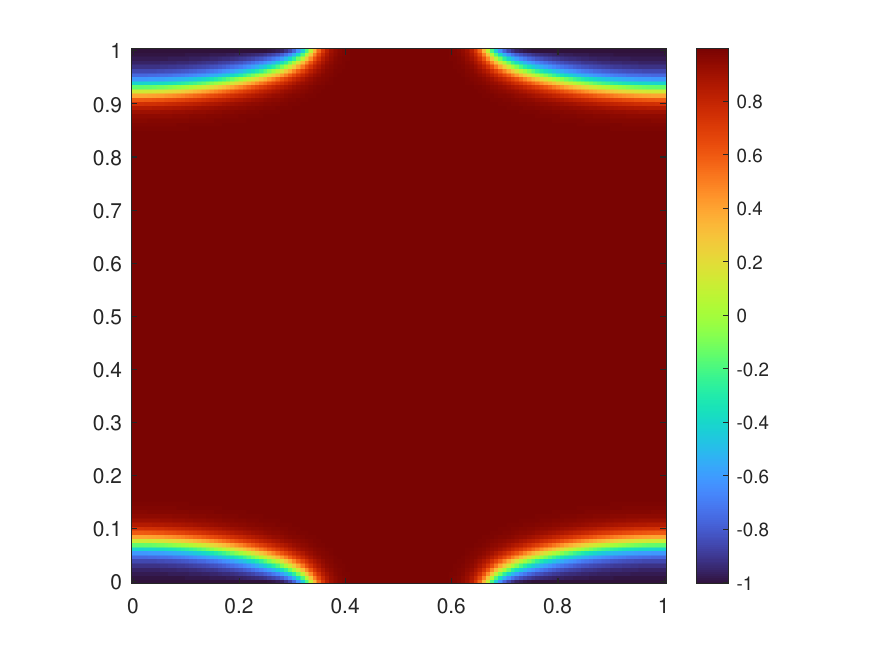}\end{minipage}
		\caption{{Numerical results of the phase-field variable $\phi$ at $t=0, 0.01, 0.04, 0.1, 0.2, 0.4$.}}\label{fig211}
	\end{figure}

\begin{figure}[htbp]
		\centering
		\begin{minipage}{0.46\linewidth}\centering\includegraphics[width=\linewidth]{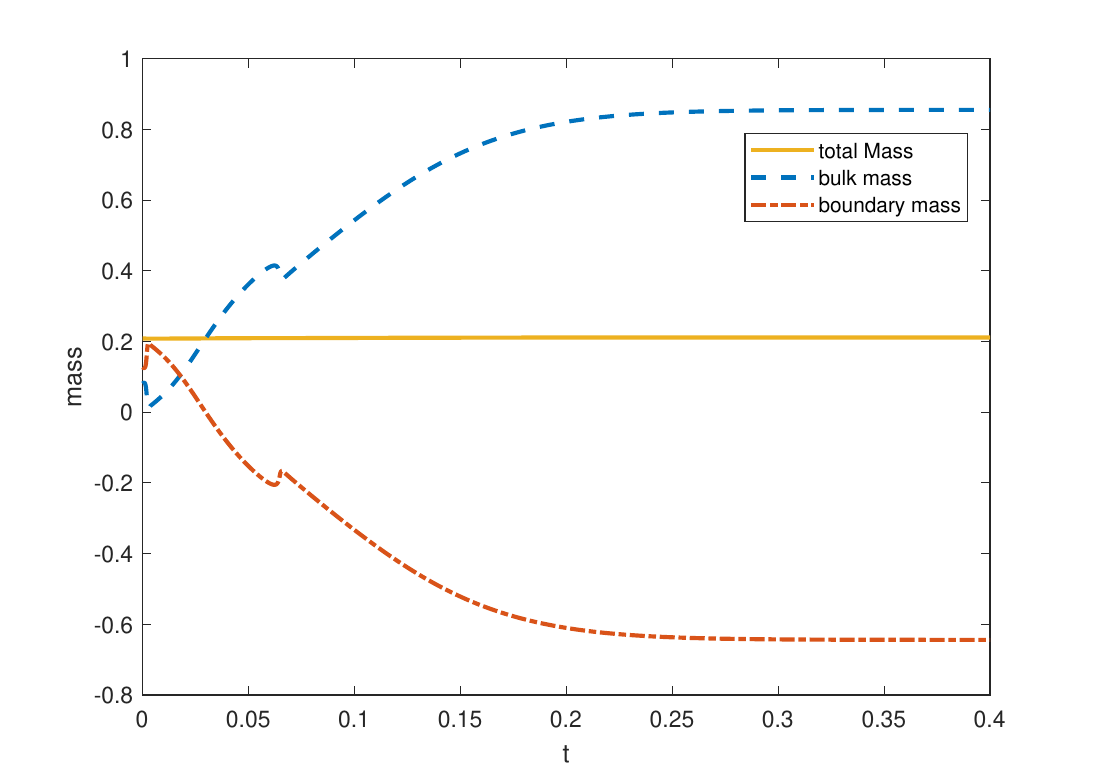}\end{minipage}\hfill
		\begin{minipage}{0.48\linewidth}\centering\includegraphics[width=\linewidth]{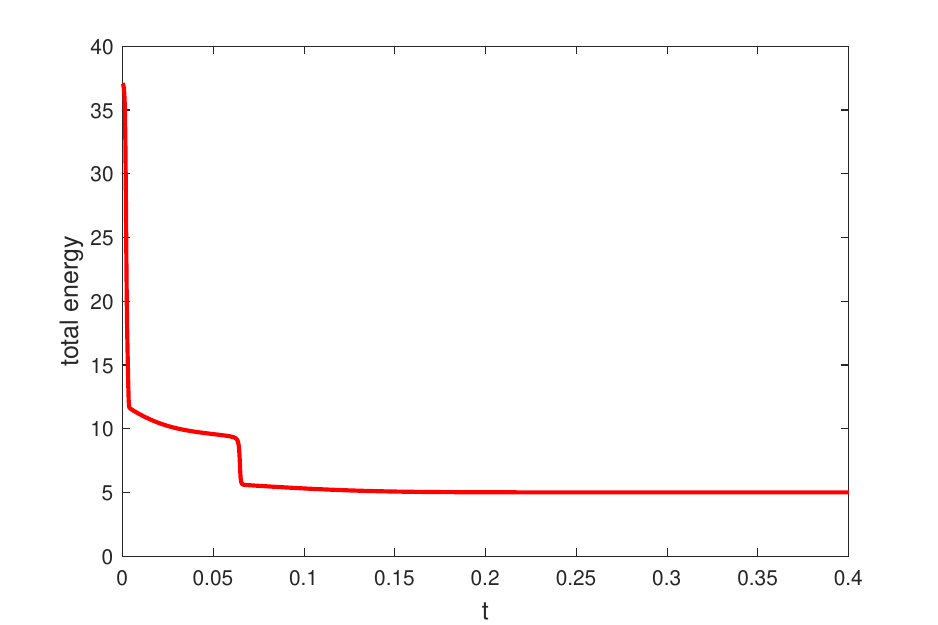}\end{minipage}
		\caption{{Mass evolution (left) and energy dissipation (right) of the GMS model.}}\label{fig_mass_energy42}
	\end{figure}

This experiment is designed to further observe the mass exchange between the bulk and the
boundary while the total mass remains constant. Here, the initial condition is taken as $$\phi^0(x,y)=\max\{0.1\sin(\pi x),0.1\sin(\pi y)\}.$$ In Figure~\ref{fig211}, the evolution of the phase variable is driven by the Cahn-Hilliard system with horizontal periodicity and vertical wetting: the initial four symmetric patterns
are enlarged along the periodic boundary ($x$-direction) and reduced along the dynamic boundaries
($y$-direction), eventually forming four symmetric droplets. During this process, the energy decreases
sharply in the early stage and then decays slowly, as observed in Figure~\ref{fig_mass_energy42}, which is a common phenomenon
for gradient flow problems. We also present the mass evolution curves in Figure~\ref{fig_mass_energy42}. It is found that the bulk mass increases and the boundary mass decreases (except that some oscillations occur occasionally during the early stage) while the total mass remains a constant.
This numerical experiment and the one in the previous subsection verify that the GMS model allows for
mass exchange between the bulk and the boundary.

    \newpage

\section{Conclusion}\label{sec:conclusion}

We developed a stabilized semi-implicit linear finite difference
scheme for the GMS model in two dimensions with polynomial double-well
potentials in the bulk and on the boundary. The highlight of this work is the convergence analysis, which can serve as a general framework in error estimate for more gradient flow problems with dynamic boundary conditions.  In order to measure the solution error both in the bulk and on the
boundary, we introduce a bulk-boundary bilinear form and the  induced norms. The corresponding Poincar\'e inequality and inverse inequalities
are established with respect to the newly defined norms. To derive an error estimate in the negative norm, a small perturbation
based on numerical integration is designed for the exact solution,
so that the resulting discrete error function lies in the zero-total-mass
space. These non-standard strategies can well fit  the essential
characteristic of the dynamic boundary conditions. Finally, we obtain the error estimate in both the $H^{-1}_{h,\mathrm c}$ and $H^1_{h,\mathrm c}$
norms with the optimal convergence order $O(\Delta t+h^2)$.
Some numerical experiments are presented to verify those theoretical results.

	\section*{Acknowledgments}
Supported by Science Challenge Project, No. TZ2026004. The research of Z. Zhang was partially supported by the NSFC No.12231003 and No.12471363.

\begingroup
\nocite{guo2026uniquely}
\bibliographystyle{siamplain}
\bibliography{references}

\begin{thebibliography}{10}

\bibitem{Bao2021CMS}
{\sc X.~Bao and H.~Zhang}, {\em {Numerical approximations and error analysis of
  the Cahn--Hilliard equation with dynamic boundary conditions}}, Commun. Math.
  Sci., 19 (2021), pp.~663--685,
  \url{https://doi.org/10.4310/CMS.2021.v19.n3.a5}.

\bibitem{bao2021numerical}
{\sc X.~Bao and H.~Zhang}, {\em {Numerical approximations and error analysis of
  the Cahn--Hilliard equation with reaction rate dependent dynamic boundary
  conditions}}, J. Sci. Comput., 87 (2021), Article~72,
  \url{https://doi.org/10.1007/s10915-021-01475-2}.

\bibitem{bullerjahn2026almost}
{\sc N.~Bullerjahn}, {\em {Error estimates for full discretization by an almost
  mass conservation technique for Cahn--Hilliard systems with dynamic boundary
  conditions}}, Numer. Math., 158 (2026), pp.~2277--2327,
  \url{https://doi.org/10.1007/s00211-026-01566-y}.

\bibitem{bullerjahn2025error}
{\sc N.~Bullerjahn and B.~Kov{\'a}cs}, {\em {Error estimates for full
  discretization of Cahn--Hilliard equation with dynamic boundary conditions}},
  IMA J. Numer. Anal., 46 (2026), pp.~713--757,
  \url{https://doi.org/10.1093/imanum/draf009}.

\bibitem{cahn1958free}
{\sc J.~W. Cahn and J.~E. Hilliard}, {\em {Free energy of a nonuniform system.
  I. Interfacial free energy}}, J. Chem. Phys., 28 (1958), pp.~258--267,
  \url{https://doi.org/10.1063/1.1744102}.

\bibitem{CalatroniColli2013}
{\sc L.~Calatroni and P.~Colli}, {\em {Global solution to the Allen--Cahn
  equation with singular potentials and dynamic boundary conditions}},
  Nonlinear Anal., 79 (2013), pp.~12--27,
  \url{https://doi.org/10.1016/j.na.2012.11.010}.

\bibitem{cherfils2010numerical}
{\sc L.~Cherfils, M.~Petcu, and M.~Pierre}, {\em {A numerical analysis of the
  Cahn--Hilliard equation with dynamic boundary conditions}}, Discrete Contin.
  Dyn. Syst., 27 (2010), pp.~1511--1533,
  \url{https://doi.org/10.3934/dcds.2010.27.1511}.

\bibitem{ColliFukaoLam2019}
{\sc P.~Colli, T.~Fukao, and K.~F. Lam}, {\em {On a coupled bulk--surface
  Allen--Cahn system with an affine linear transmission condition and its
  approximation by a Robin boundary condition}}, Nonlinear Anal., 184 (2019),
  pp.~116--147, \url{https://doi.org/10.1016/j.na.2018.10.018}.

\bibitem{ErnGuermond2021}
{\sc A.~Ern and J.-L. Guermond}, {\em {Local inverse and functional
  inequalities}}, in {Finite Elements I: Approximation and Interpolation},
  vol.~72 of {Texts in Applied Mathematics}, Springer, Cham, 2021,
  pp.~137--146, \url{https://doi.org/10.1007/978-3-030-56341-7_12}.

\bibitem{fischer1997novel}
{\sc H.~P. Fischer, P.~Maass, and W.~Dieterich}, {\em {Novel surface modes in
  spinodal decomposition}}, Phys. Rev. Lett., 79 (1997), pp.~893--896,
  \url{https://doi.org/10.1103/PhysRevLett.79.893}.

\bibitem{fischer1998time}
{\sc H.~P. Fischer, J.~Reinhard, W.~Dieterich, J.-F. Gouyet, P.~Maass,
  A.~Majhofer, and D.~Reinel}, {\em {Time-dependent density functional theory
  and the kinetics of lattice gas systems in contact with a wall}}, J. Chem.
  Phys., 108 (1998), pp.~3028--3037, \url{https://doi.org/10.1063/1.475690}.

\bibitem{goldstein2011cahn}
{\sc G.~R. Goldstein, A.~Miranville, and G.~Schimperna}, {\em {A Cahn--Hilliard
  model in a domain with non-permeable walls}}, Phys. D, 240 (2011),
  pp.~754--766, \url{https://doi.org/10.1016/j.physd.2010.12.007}.

\bibitem{guo2016h2}
{\sc J.~Guo, C.~Wang, S.~M. Wise, and X.~Yue}, {\em {An \(H^2\) convergence of
  a second-order convex-splitting, finite difference scheme for the
  three-dimensional Cahn--Hilliard equation}}, Commun. Math. Sci., 14 (2016),
  pp.~489--515, \url{https://doi.org/10.4310/CMS.2016.v14.n2.a8}.

\bibitem{guo2026uniquely}
{\sc Y.~Guo, C.~Wang, S.~M. Wise, and Z.~Zhang}, {\em {A uniquely solvable and
  positivity-preserving finite difference scheme for the
  Flory--Huggins--Cahn--Hilliard equation with dynamical boundary condition}},
  J. Comput. Appl. Math., 472 (2026), Article~116789,
  \url{https://doi.org/10.1016/j.cam.2025.116789}.

\bibitem{guo2025convergence}
{\sc Y.~Guo, C.~Wang, and Z.~Zhang}, {\em {Convergence analysis of
  positivity-preserving finite difference scheme for the
  Flory--Huggins--Cahn--Hilliard equation with dynamical boundary condition}},
  2025, \url{https://doi.org/10.48550/arXiv.2511.02298}.
\newblock arXiv:2511.02298.

\bibitem{harder2022error}
{\sc P.~Harder and B.~Kov{\'a}cs}, {\em {Error estimates for the Cahn--Hilliard
  equation with dynamic boundary conditions}}, IMA J. Numer. Anal., 42 (2022),
  pp.~2589--2620, \url{https://doi.org/10.1093/imanum/drab045}.

\bibitem{israel2015numerical}
{\sc H.~Israel, A.~Miranville, and M.~Petcu}, {\em {Numerical analysis of a
  Cahn--Hilliard type equation with dynamic boundary conditions}}, Ricer. Mat.,
  64 (2015), pp.~25--50, \url{https://doi.org/10.1007/s11587-014-0187-7}.

\bibitem{knopf2021phase}
{\sc P.~Knopf, K.~F. Lam, C.~Liu, and S.~Metzger}, {\em {Phase-field dynamics
  with transfer of materials: the Cahn--Hilliard equation with reaction rate
  dependent dynamic boundary conditions}}, ESAIM Math. Model. Numer. Anal., 55
  (2021), pp.~229--282, \url{https://doi.org/10.1051/m2an/2020090}.

\bibitem{LeeLee2026}
{\sc G.~Lee and S.~Lee}, {\em {Thermodynamical Allen--Cahn equation with
  high-order polynomial free energy}}, Commun. Comput. Phys., 40 (2026),
  pp.~327--359, \url{https://doi.org/10.4208/cicp.OA-2025-0095}.

\bibitem{liu2019energetic}
{\sc C.~Liu and H.~Wu}, {\em {An energetic variational approach for the
  Cahn--Hilliard equation with dynamic boundary condition: model derivation and
  mathematical analysis}}, Arch. Ration. Mech. Anal., 233 (2019), pp.~167--247,
  \url{https://doi.org/10.1007/s00205-019-01356-x}.

\bibitem{liu2024efficient}
{\sc X.~Liu, J.~Shen, and N.~Zheng}, {\em {Efficient energy stable numerical
  schemes for Cahn--Hilliard equations with dynamical boundary conditions}}, J.
  Comput. Phys., 509 (2024), Article~113037,
  \url{https://doi.org/10.1016/j.jcp.2024.113037}.

\bibitem{meng2023second}
{\sc X.~Meng, X.~Bao, and Z.~Zhang}, {\em {Second order stabilized
  semi-implicit scheme for the Cahn--Hilliard model with dynamic boundary
  conditions}}, J. Comput. Appl. Math., 428 (2023), Article~115145,
  \url{https://doi.org/10.1016/j.cam.2023.115145}.

\bibitem{meng2025second}
{\sc X.~Meng, X.~Bao, and Z.~Zhang}, {\em {Second-order linear stabilized
  semi-implicit Crank--Nicolson scheme for the Cahn--Hilliard model with
  dynamic boundary conditions}}, Commun. Comput. Phys., 37 (2025),
  pp.~137--170, \url{https://doi.org/10.4208/cicp.OA-2022-0269}.

\bibitem{metzger2021efficient}
{\sc S.~Metzger}, {\em {An efficient and convergent finite element scheme for
  Cahn--Hilliard equations with dynamic boundary conditions}}, SIAM J. Numer.
  Anal., 59 (2021), pp.~219--248, \url{https://doi.org/10.1137/19M1280740}.

\bibitem{metzger2023convergent}
{\sc S.~Metzger}, {\em {A convergent SAV scheme for Cahn--Hilliard equations
  with dynamic boundary conditions}}, IMA J. Numer. Anal., 43 (2023),
  pp.~3593--3627, \url{https://doi.org/10.1093/imanum/drac078}.

\bibitem{okumura2024structure}
{\sc M.~Okumura and T.~Fukao}, {\em {Structure-preserving schemes for
  Cahn--Hilliard equations with dynamic boundary conditions}}, Discrete Contin.
  Dyn. Syst. Ser. S, 17 (2024), pp.~362--394,
  \url{https://doi.org/10.3934/dcdss.2023207}.

\bibitem{thompson1989contact}
{\sc P.~A. Thompson and M.~O. Robbins}, {\em Simulations of contact-line
  motion: Slip and the dynamic contact angle}, Phys. Rev. Lett., 63 (1989),
  pp.~766--769, \url{https://doi.org/10.1103/PhysRevLett.63.766}.

\bibitem{wise2009energy}
{\sc S.~M. Wise, C.~Wang, and J.~S. Lowengrub}, {\em {An energy-stable and
  convergent finite-difference scheme for the phase field crystal equation}},
  SIAM J. Numer. Anal., 47 (2009), pp.~2269--2288,
  \url{https://doi.org/10.1137/080738143}.

\bibitem{H2022}
{\sc H.~Wu}, {\em {A review on the Cahn--Hilliard equation: classical results
  and recent advances in dynamic boundary conditions}}, Electron. Res. Arch.,
  30 (2022), pp.~2788--2832, \url{https://doi.org/10.3934/era.2022143}.

\bibitem{xu2026stable}
{\sc D.~Xu and Z.~Zhang}, {\em {A stable, linear fully discrete scheme and
  analysis for the Cahn--Hilliard equation with dynamic boundary condition}},
  Numer. Methods Partial Differ. Equ., 42 (2026), Article~e70099,
  \url{https://doi.org/10.1002/num.70099}.

\end{thebibliography}
\endgroup

\end{CJK*}
\end{document}